\documentclass{amsart}
\usepackage{appendix}
\usepackage{tabularx}
\usepackage[numbers,sort&compress]{natbib}
\usepackage{color}
\usepackage[colorlinks=true,linkcolor=blue,citecolor=blue,urlcolor=blue]{hyperref}
\newtheorem{theorem}{Theorem}[section]
\newtheorem{lemma}[theorem]{Lemma}

\theoremstyle{definition}

\newtheorem{prop}[theorem]{Proposition}

\theoremstyle{remark}
\newtheorem{remark}[theorem]{Remark}
\numberwithin{equation}{section}
\allowdisplaybreaks[4]

\begin{document}

\title[Sharp asymptotics and rigidity of Gromov's conjecture]{Sharp Asymptotics and rigidity of Gromov's conjecture of volume growth}


\author[C. Li]{Chuanhuan Li}
\address[C. Li]{ Shanghai Institute for Mathematics and Interdisciplinary Sciences (SIMIS), Shanghai 200433, China \newline
${\quad}$ Research Institute of Intelligent Complex Systems, Fudan University, Shanghai 200433, China}
\curraddr{}
\email{chli@simis.cn}
\thanks{China Postdoctoral Science Foundation (2026M793350)}

\author[R. Li]{Ronggang Li}
\address[R. Li]{School of Mathematics and Statistics, Nanjing University of Information Science and Technology, Nanjing, China}
\email{003705@nuist.edu.cn}
\thanks{Open Project Program of the Key Laboratory of Mathematics and Complex System at Beijing Normal University (Grant No. 202501)}

\subjclass[2020]{Primary {53C21, 53C23}}

\keywords{}

\date{}

\dedicatory{}

\begin{abstract}
Let $(M^n,g)$ be a complete noncompact Riemannian manifold with nonnegative Ricci curvature and scalar curvature bounded below by a positive constant $\sigma$. We establish the sharp asymptotic volume growth estimate
\[
 \limsup_{R\to\infty}
 \frac{\operatorname{Vol}_g(B_R(p))}{R^{n-2}}
 \leq \frac{8\pi}{\sigma}\,|B_{n-2}|,
\]
where $|B_{n-2}|$ denotes the volume of the Euclidean unit ball in $\mathbb R^{n-2}$. The optimal coefficient is attained by the round product
$S^2(\sqrt{2/\sigma})\times\mathbb R^{n-2}$.
We further show that equality characterizes this product in dimensions three and four, whereas rigidity fails in every dimension $n\geq5$, even under strictly positive Ricci curvature.

{{\bf Keywords}: Volume growth, scalar curvature, rigidity}
\end{abstract}

\maketitle

\section{Introduction}
Let $(M^n,g)$, $n\geq 3$, be a complete, connected, noncompact Riemannian manifold. Throughout this paper, manifolds are assumed to have empty boundary unless otherwise stated. By the Bishop–Gromov volume comparison theorem, nonnegative Ricci curvature implies 
$${\rm Vol}_g(B_R(p))\leq |B_{n}|R^n$$
for every $p\in M$ and $R>0$, where $|B_{n}|$ denotes the volume of the Euclidean unit $n$-ball. In 1986, Gromov \cite{Gro86} asked whether an additional uniform positive lower bound for the scalar curvature forces the volume growth to lose two dimensions. More precisely, under
\[
 \operatorname{Ric}_g\geq0,\qquad
 \operatorname{Scal}_g\geq1,
\]
he proposed a uniform estimate of the form
\begin{equation}\label{eq:Gromov-intro}
 \operatorname{Vol}_g(B_R(p))\leq C(n)R^{n-2},
 \qquad p\in M,\quad R>0.
\end{equation}
The exponent is suggested by the model ${S}^2\times\mathbb R^{n-2}$.

The three-dimensional case was established by Munteanu and Wang \cite{MW26}, with another proof and extensions by Chodosh, Li and Stryker \cite{CLS23}. Wei, Xu and Zhang \cite{WXZ25} subsequently proved a sharp asymptotic linear volume-growth estimate together with a rigidity theorem in dimension three. In higher dimensions, Wang, Xie, Zhu and Zhu \cite{WXZZ24} obtained a codimension-two bound after taking an infimum over the centers of balls at each radius. Recently, the uniform estimate \eqref{eq:Gromov-intro} was proved in all dimensions independently by Ge \cite{Ge26}, Kong and Zhu \cite{KZ26}, and Antonelli \cite{Ant26}. These results determine the sharp \emph{order} of volume growth. A natural next question is whether the optimal \emph{asymptotic coefficient} can be identified.

To see the expected constant, consider the Riemannian product
\[
 (M_\sigma,g_\sigma)=
 S^2\!\left(\sqrt{\frac{2}{\sigma}}\right)
 \times\mathbb R^{n-2},
 \qquad \sigma>0,
\]
where $S^2(r)$ denotes the round two-sphere of radius $r$.
Since $\operatorname{Scal}_{g_\sigma}=\sigma$ and
$\operatorname{Area}\bigl(S^2(\sqrt{2/\sigma})\bigr)=8\pi/\sigma$,
the product-distance formula yields
\begin{equation}\label{eq:model-intro}
 \lim_{R\to\infty}
 \frac{\operatorname{Vol}_{g_\sigma}(B_R(p))}
      {|B_{n-2}|R^{n-2}}
 =\frac{8\pi}{\sigma},
\end{equation}
where $|B_{n-2}|$ is the volume of the Euclidean unit $(n-2)$-ball.
Our first main result shows that this is the universal sharp asymptotic coefficient.
\begin{theorem}\label{thm:sharp-intro}
Let $(M^n,g)$, $n\geq3$, be a smooth, complete, connected, noncompact
Riemannian manifold. Assume that
\[
 \operatorname{Ric}_g\geq0,\qquad
 \operatorname{Scal}_g\geq\sigma>0.
\]
Then for every fixed $p\in M$,
\begin{equation}\label{eq:sharp-intro}
 \limsup_{R\to\infty}
 \frac{\operatorname{Vol}_g(B_R(p))}
      {|B_{n-2}|R^{n-2}}
 \leq\frac{8\pi}{\sigma}.
\end{equation}
The constant is optimal and is attained by
${S}^{2}(\sqrt{2/\sigma})\times\mathbb R^{n-2}$.
\end{theorem}
\begin{remark}
    Theorem~\ref{thm:sharp-intro} concerns the limit as $R\to\infty$
with the center $p$ fixed. It is not an assertion that the same
sharp coefficient controls the volume of \emph{every} finite-radius ball on an arbitrary manifold. In particular, the conclusion is distinct from the effective uniform estimate \eqref{eq:Gromov-intro}.
\end{remark}

The next issue is rigidity. Since the round product attains equality
in \eqref{eq:sharp-intro}, one might expect that the equality case
forces an isometric Euclidean splitting. Together with the rigidity theorem in dimension three in \cite{WXZ25}, we get the following.
\begin{theorem}\label{thm:nonrigid-intro}
Let $(M^n,g)$, $n\geq3$, be a smooth, complete, connected, noncompact
Riemannian manifold. Assume that
\[
 \operatorname{Ric}_g\geq0,\qquad
 \operatorname{Scal}_g\geq\sigma>0.
\]
Then for every fixed $p\in M$,
\begin{itemize}
\item[(i)] When $n=3,4$, equality in \eqref{eq:sharp-intro}
holds if and only if $M$ is isometric to ${S}^{2}(\sqrt{2/\sigma})\times\mathbb{R}^{m}$ with $m=n-2$.
\item[(ii)] When $n\geq5$, there exists a smooth complete metric
$g$ on $ S^2\times  \mathbb R^{n-2}$ such that
\[
 \operatorname{Ric}_g>0,\qquad
 \operatorname{Scal}_g>\sigma,\qquad
 \inf_M\operatorname{Scal}_g=\sigma,
\]
and for every $p\in M$,
\begin{equation}\label{eq:nonrigid-intro}
 \lim_{R\to\infty}
 \frac{\operatorname{Vol}_g(B_R(p))}
      {|B_{n-2}|R^{n-2}}
 =\frac{8\pi}{\sigma}.
\end{equation}
Moreover, for all $p\in M$ and every finite $R>0$,
\begin{equation}\label{eq:strict-finite-intro}
 \operatorname{Vol}_g(B_R(p))
 <\frac{8\pi}{\sigma}\,|B_{n-2}|R^{n-2}.
\end{equation}
Consequently, equality in the asymptotic estimate does not force an
isometric Euclidean splitting, even after passing to the universal cover.
\end{itemize}
\end{theorem}

We sketch the main geometric idea behind the proof. By scaling, we may assume that $\operatorname{Scal}_g\geq2$.
Set $m=n-2$ and define the normalized heat entropy by
\[
 \omega_t(x)
 =-\int_M H_{t}(x,y)\log H_{t}(x,y)\,d\mu(y)
 -\frac{m}{2}\log(4\pi et),
\]
where $H_{t}(x,y)$ denotes the heat kernel on $M$.
The basic heat kernel estimates give
\[
 \operatorname{Vol}_g(B_R(o))
 \asymp e^{\omega_{R^2}(o)}R^m.
\]
Together with the uniform upper bound for $\omega_t$,
this yields Gromov's volume growth estimate.

To determine the sharp coefficient, we first establish
an integrated entropy dissipation estimate using a heat
semigroup commutator. This allows us to recover the
asymptotic identity
\[
 \frac{\operatorname{Vol}_g(B_R(o))}{|B_m|R^m}
 =e^{\omega_{R^2}(o)}+o(1).
\]
It remains to establish the sharp entropy bound
$$\limsup_{t\to\infty}\sup_{x\in M}\omega_t(x)
\leq\log(4\pi).$$
By considering a sequence realizing the maximal entropy,
we reduce this problem to estimating the density of
a Euclidean limit. Using harmonic splitting maps,
we control this density by the area of a two-dimensional
factor of a noncollapsed Ricci limit space.
Finally, Bochner's formula and the Gauss--Bonnet theorem
yield the optimal area bound $4\pi$, establishing the sharp volume growth bound.

We finally address rigidity in dimension four.
Suppose that equality holds in the sharp volume growth
bound. Then there exists a sequence $R_i\to\infty$ such
that
\[
 \omega_{R_i^2}(o)\longrightarrow\log(4\pi).
\]
By extending the entropy dissipation argument to moving
poles, we recover the exact two-point Gaussian heat kernel
on the limiting space and obtain
\[
 (M,R_i^{-1}d_g,o)
 \longrightarrow(\mathbb R^2,|\cdot|,0)
\]
in the pointed Gromov--Hausdorff sense.

The main geometric difficulty is to deduce an isometric
splitting of $M$ from a single planar blow-down.
Using harmonic splitting maps, we construct an auxiliary
metric and density on a two-dimensional disk.
A weighted Bochner identity, together with Stokes'
theorem, allows us to eliminate the splitting defect
and conclude that
\[
 M\cong\mathbb R^2\times N^2.
\]
The equality assumption implies that
$\operatorname{Area}(N)=4\pi$.
Since $K_N\geq1$, the Gauss--Bonnet theorem forces
$N$ to be isometric to the unit round sphere,
establishing the desired rigidity.

${}$

\textbf{Acknowledgments.}\ \ 
The authors would like to thank Prof. Jian Ge for suggesting this question to us and for helpful discussions.

${}$

{\bf Declaration of AI}. 
The authors began investigating this problem in August 2026
and explored various entropy functionals. In subsequent
discussions, ChatGPT (OpenAI) suggested using the normalized
heat entropy $\omega_t$ defined in \eqref{eq:hk-omega}.
The proofs of Theorem~\ref{thm:sharp-intro} and the rigidity
result for $n=4$ were developed in collaboration with ChatGPT,
which also proposed the counterexamples for $n\geq5$.
The authors assume primary responsibility for the manuscript
and its mathematical correctness.

\section{Heat Entropy and Gromov's Volume Growth Bound}\label{section2}
Let $(M^n,g)$ be a complete, connected, noncompact Riemannian manifold without boundary, with $n\geq 3$. Throughout this section, we assume that
$$
    {\rm Ric}_g\geq 0,
    \qquad
    {\rm Scal}_g\geq 2.
$$
Set $m=n-2$ and write $d\mu=d {\rm Vol}_g$.

We use the convention
$$\Delta={\rm div}\nabla$$
and denote by $H_{t}(x,y)=H(x,y,t)$ the heat kernel associated
with the heat equation
$$\partial_t u=\Delta u.$$
The corresponding heat semigroup for a function is defined by
$$P_t f(x)=\int_M H_{t}(x,y)f(y)\,d\mu(y).$$
Completeness and nonnegative Ricci curvature imply the conservation of mass
$$\int_M H_{t}(x,y)\,d\mu(y)=1.$$
Moreover, the heat kernel satisfies the symmetry
and semigroup properties
$$H_{t}(x,y)=H_{t}(y,x)$$
and
$$H_{t+s}(x,y)=\int_M H_{t}(x,z)H_{s}(z,y)\,d\mu(z).$$

Throughout this section, $C$ denotes a positive
constant depending only on the dimension $n$,
whose value may change from line to line.


For every $x\in M$ and $t>0$, we define the heat entropy by
\begin{align}\label{eq:hk-H}
    \mathcal{H}_{t}(x)=-\int_M H_{t}(x,y)\log H_{t}(x,y)\,d\mu(y).
\end{align}
We also introduce the scaled Fisher information in the starting point $x$ by
\begin{align}\label{eq:hk-J}
    J_t(x)=2t\int_M H_{t}(x,y)|\nabla_x\log H_{t}(x,y)|^2\,d\mu(y).
\end{align}
Finally, set $m=n-2$, we define the normalized heat entropy by
\begin{align}\label{eq:hk-omega}
    \omega_t(x)=\mathcal{H}_{t}(x)-\frac{m}{2}\log(4\pi et). 
\end{align}
\begin{remark}
In fact, The normalization in \eqref{eq:hk-omega} is motivated by the Euclidean heat kernel.
\end{remark}








We first recall three basic estimates for the
heat kernel on complete Riemannian manifolds
with nonnegative Ricci curvature.
\begin{lemma}\label{heat estimate}
Let $(M^n,g)$ be a complete Riemannian manifold with ${\rm Ric}_g\geq 0$. For $x,y\in M$ and $t>0$, set
$$D=\frac{d(x,y)}{\sqrt t},
    \qquad
    V_t(x)=\mu(B_{\sqrt t}(x)).
$$
Then the following estimates hold.
\begin{itemize}
    \item[(i)] For every $0<\varepsilon<1$, there exists a constant $C_\varepsilon=C(n,\varepsilon)>0$ such that
\begin{align}
    C_\varepsilon^{-1}
    \exp\left(-\frac{D^2}{4-\varepsilon}\right)
    \leq
    V_t(x)H_{t}(x,y)
    \leq
    C_\varepsilon
    \exp\left(-\frac{D^2}{4+\varepsilon}\right).\notag
\end{align}
    \item[(ii)] There exists a dimensional constant $C>0$ such that
\begin{align}
    \sqrt t\,|\nabla_x\log H_{t}(x,y)|
    \leq C(1+D).\notag
\end{align}
    \item[(iii)] There exists a dimensional constant $C>0$ such that
\begin{align}
    t|\partial_t H_{t}(x,y)|+t^{3/2}|\nabla_x\partial_t H_{t}(x,y)|
    \leq C(1+D)^3H_{t}(x,y).\notag
\end{align}
\end{itemize}
\end{lemma}

\begin{proof}
The first estimate is from the Li-Yau heat kernel estimates. See also \cite[Theorem~1.1]{JLZ16}. The second gradient estimate is from \cite[Theorem~1]{Kot07}.

Now, we prove the third estimate using the first estimate. By the Bishop-Gromov volume comparison theorem,
$$\mu(B_{Lr}(x))\leq L^n\mu(B_r(x)),\qquad L\geq1.$$
Combining this inequality with the upper bound of $({\rm i})$ and summing over the annuli
$$j\leq\frac{d(x,y)}{\sqrt t}<j+1,\qquad j=0,1,2,\ldots,$$
for some dimensional constant $c>0$, we obtain
\begin{equation}\label{eq:hk-moment}
    \int_M H_{t}(x,y)
    \exp\left(c\frac{d(x,y)^2}{t}\right)
    d\mu(y)
    \leq C.
\end{equation}

By the semigroup property,
$$H_{t}(x,y)=\int_M H_{\frac{t}{2}}(x,z)H_{\frac{t}{2}}(z,y)\,d\mu(z).$$
Hence
$$d\nu(z)=\frac{H_{\frac{t}{2}}(x,z)H_{\frac{t}{2}}(z,y)}{H_{t}(x,y)}\,d\mu(z)$$
defines a probability measure. The first estimate with pole $y$ implies
$$
    \frac{H_{\frac{t}{2}}(z,y)}{H_{t}(x,y)}
    \leq C\exp(CD^2).
$$
Therefore, by \eqref{eq:hk-moment},
$$\nu\{z:d(x,z)>L\sqrt t\}\leq\min\left\{1,C\exp(CD^2-cL^2)\right\}.$$

We define
$$A(z)=\frac{d(x,z)+d(z,y)}{\sqrt t}.$$
Integrating the preceding tail estimate and using the triangle inequality, we obtain
\begin{align}
    \int_M(1+A(z))^k\,d\nu(z)
    \leq C_k(1+D)^k,
    \qquad k=2,3.\notag
\end{align}
The heat equation and integration by parts give
\begin{align}
\partial_t H_{t}(x,y)&=\int_M\Delta_zH_{\frac{t}{2}}(x,z)
H_{\frac{t}{2}}(z,y)\,d\mu(z)\notag\\
&=-\int_M\left\langle\nabla_zH_{\frac{t}{2}}(x,z),\nabla_zH_{\frac{t}{2}}(z,y)\right\rangle d\mu(z).\notag
\end{align}

Using $({\rm ii})$, we deduce
\begin{align}
    t|\partial_t H_{t}(x,y)|\leq CH_{t}(x,y)\int_M(1+A(z))^2\,d\nu(z)\leq C(1+D)^2H_{t}(x,y).\notag
\end{align}
To estimate the mixed derivative, we use
$$\nabla_x\partial_t H_{t}(x,y) =\int_M\nabla_xH_{\frac{t}{2}}(x,z)
    \left.\partial_s H_{s}(z,y)\right|_{s=\frac{t}{2}}d\mu(z).$$
Then $({\rm ii})$  and the time derivative estimate just proved imply
\begin{align}
    t^{3/2}|\nabla_x\partial_t H_{t}(x,y)|
    &\leq CH_{t}(x,y)\int_M(1+A(z))^3\,d\nu(z)\notag\\
    &\leq C(1+D)^3H_{t}(x,y).\notag
\end{align}
Combining the last two estimates proves $({\rm iii})$.
\end{proof}

We next establish the relation between heat entropy and the volume of geodesic balls. By Lemma \ref{heat estimate},
$$|\log(H_{t}(x,y)V_t(x))| \leq C(1+D^2).$$
Using the conservation of mass and \eqref{eq:hk-moment}, we obtain
\begin{align}
    |\mathcal{H}_{t}(x)-\log V_t(x)|\leq C,\notag
\end{align}
which means
\begin{align}\label{eq:hk-volume}
    \left|\mathcal{H}_{t}(x)-\log{\rm Vol}_g(B_{\sqrt t}(x))\right|\leq C.
\end{align}
This inequality allows us to convert an upper bound for the heat entropy into a volume growth estimate.

We now use the scalar curvature assumption to obtain an improved upper bound for $J_t$.

\begin{lemma}\label{lem:hk-J}
Let $(M^n,g)$ be a complete Riemannian manifold satisfying
$$ {\rm Ric}_g\geq0,\qquad{\rm Scal}_g\geq2.$$
Then there exists a positive constant $C=C(n)$ such that
\begin{equation}\label{eq:hk-J-bound}
    0\leq J_t(x)\leq n-2+Ct^{-1/3}
\end{equation}
for every $x\in M$ and every $t\geq1$.
\end{lemma}
\begin{proof}
We apply the heat-averaged estimate of Ge \cite[Theorem~3.1]{Ge26}, which holds under the weaker scalar curvature lower bound ${\rm Scal}_g\geq1$. As \cite{Ge26}, we define
$$E_t(x)=\frac{t}{2}\bigl(n-J_t(x)\bigr)$$
and put $ h_r(x,y)=-\log H_r(x,y).$

In our notation, (2.15)-(2.17) in \cite{Ge26} can be written as
\begin{align}
    Q_r(x) =4r^2\int_M H_r(x,y)
    \Bigg(\left|\nabla_x^2h_r-\frac{g_x}{2r}\right|^2+
    {\rm Ric}_x(\nabla_xh_r,\nabla_xh_r)\Bigg)d\mu(y).\notag
\end{align}
By Proposition 2.9 in \cite{Ge26}, we have
$$(\partial_t-\Delta_x)E_t(x)=\frac12Q_t(x).$$
Since $E_t\geq0$, the heat semigroup comparison
in (5.3) of \cite{Ge26} gives
\begin{equation}\label{eq:hk-E}
    E_t(x)\geq\frac12\int_1^t P_{t-r}Q_r(x)\,dr.
\end{equation}
On the other hand, Theorem 3.1 in \cite{Ge26} implies that
\begin{equation}\label{eq:hk-Q}
    P_{t-r}Q_r(x)\geq 2-C\left(\frac1r+\frac1{t-r}\right)^{\frac{1}{3}}
\end{equation}
for every $1\leq r<t$.
Substituting \eqref{eq:hk-Q} into \eqref{eq:hk-E}, we obtain
\begin{align}
    E_t(x)&\geq\frac12\int_1^t\left[2-C\left(\frac1r+\frac1{t-r}
    \right)^{\frac{1}{3}}\right]dr\notag\\
    &\geq t-1-C\int_1^t\left(r^{-\frac{1}{3}}+(t-r)^{-\frac{1}{3}}
    \right)dr.\notag
\end{align}
Here we used the elementary inequality
$$(a+b)^{\frac{1}{3}}\leq a^{\frac{1}{3}}+b^{\frac{1}{3}},\qquad a,b\geq0.
$$

A direct computation gives
\begin{align}
    \int_1^t r^{-\frac{1}{3}}\,dr&=\frac32(t^{\frac{2}{3}}-1),\notag\\
    \int_1^t(t-r)^{-\frac{1}{3}}\,dr&=\frac32(t-1)^{\frac{2}{3}}.\notag
\end{align}
Consequently,
$$E_t(x)\geq t-1-Ct^{2/3}\geq t-Ct^{2/3}.$$
Recalling the definition of $E_t$, we obtain
\begin{align}
    J_t(x)=n-\frac{2E_t(x)}t\leq n-\frac2t(t-Ct^{2/3})\leq n-2+Ct^{-1/3}.\notag
\end{align}
The nonnegativity of $J_t$ follows directly from its definition, and the estimate at $t=1$ follows by continuity. This completes the proof.
\end{proof}


Next, we establish a uniform upper bound for $\omega_t$.
\begin{prop}\label{prop:hk-omega}
For every $x\in M$ and $t\geq b\geq1$,
\begin{equation}\label{eq:hk-propagate}
    \omega_t(x)\leq P_{t-b}\omega_b(x)+C\left(b^{-1/3}-t^{-1/3}\right).
\end{equation}
In particular, there exists a dimensional constant $C>0$ such that
\begin{equation}\label{eq:hk-omega-bound}
    \sup_{x\in M}\omega_t(x)\leq C,
    \qquad t\geq1.
\end{equation}
\end{prop}
\begin{proof}
We first derive the evolution equation for the heat entropy. Since $H_{t}(x,y)$ satisfies the heat equation,
$$\partial_t H_{t}(x,y)=\Delta_x H_{t}(x,y),$$
we have
$$\partial_t(-H_{t}(x,y)\log H_{t}(x,y))=-(1+\log H_{t}(x,y))\partial_t H_{t}(x,y).$$
On the other hand,
$$\Delta_x(-H_{t}(x,y)\log H_{t}(x,y))=-(1+\log H_{t}(x,y))\Delta_xH_{t}(x,y)-\frac{|\nabla_xH_{t}(x,y)|^2}{H_{t}(x,y)}.
$$
Subtracting these identities yields
$$(\partial_t-\Delta_x)(-H_{t}(x,y)\log H_{t}(x,y)) =\frac{|\nabla_xH_{t}(x,y)|^2}{H_{t}(x,y)}.
$$
Equivalently,
$$(\partial_t-\Delta_x)(-H_{t}(x,y)\log H_{t}(x,y)) = H_{t}(x,y)|\nabla_x\log H_{t}(x,y)|^2.
$$
Integrating with respect to $y$, we obtain
\begin{align}
    (\partial_t-\Delta_x)\mathcal{H}_{t}(x)=\int_M H_{t}(x,y)
    |\nabla_x\log H_{t}(x,y)|^2\,d\mu(y)=
    \frac{J_t(x)}{2t}.\notag
\end{align}

By the definition of $\omega_t$,
$$\omega_t(x)=\mathcal{H}_{t}(x)-\frac m2\log(4\pi et).$$
Therefore,
\begin{align}\label{eq:hk-evolution}
    (\partial_t-\Delta_x)\omega_t(x)=
    \frac{J_t(x)}{2t}-\frac m{2t}=
    \frac{J_t(x)-m}{2t}.
\end{align}
Since $m=n-2$, Lemma~\ref{lem:hk-J} implies
$$J_t(x)-m\leq Ct^{-\frac{1}{3}}.$$
Substituting this estimate into \eqref{eq:hk-evolution}, we conclude that
\begin{align}\label{eq:hk-subsolution}
    (\partial_t-\Delta_x)\omega_t(x)\leq Ct^{-\frac{4}{3}}.
\end{align}

Fix $x\in M$ and $t>b\geq1$. For $r\in[b,t)$, we define
$$\Phi(r)=P_{t-r}\omega_r(x).$$
Differentiating with respect to $r$, we obtain
\begin{align}
    \Phi'(r)&=-\Delta P_{t-r}\omega_r(x)+P_{t-r}\partial_r\omega_r(x)\notag\\
    &=P_{t-r}\bigl((\partial_r-\Delta)\omega_r\bigr)(x).\notag
\end{align}
Using \eqref{eq:hk-subsolution}, positivity of the heat semigroup and $P_s1=1$, we get
$$\Phi'(r)\leq Cr^{-4/3}P_{t-r}1=Cr^{-4/3}.
$$
Integrating the inequality for $\Phi'$ from
$b$ to $t$, we obtain
\begin{align}
    \omega_t(x)-P_{t-b}\omega_b(x)\leq
    C\int_b^t r^{-4/3}\,dr=
    3C\left(b^{-1/3}-t^{-1/3}\right).\notag
\end{align}
After adjusting the dimensional constant, this proves \eqref{eq:hk-propagate}.

It remains to estimate the initial entropy at time $b=1$. Let $|B_{n}|$ denote the volume of the Euclidean unit $n$-ball. By the Bishop-Gromov volume comparison theorem,
$$  \mu(B_1(x))\leq|B_{n}|.$$
Combining this inequality with \eqref{eq:hk-volume}, we obtain
$$\mathcal{H}_1(x)\leq\log\mu(B_1(x))+C\leq\log|B_{n}|+C.
$$
Consequently,
$$\omega_1(x) =\mathcal{H}_1(x)-\frac m2\log(4\pi e)\leq C(n).
$$
Taking $b=1$ in \eqref{eq:hk-propagate},
we deduce
\begin{align}
    \omega_t(x)\leq P_{t-1}\omega_1(x)+C(1-t^{-1/3})\leq\sup_{y\in M}\omega_1(y)+C\leq C(n).\notag
\end{align}
This proves the desired uniform upper bound.
\end{proof}


We now prove the volume growth estimate conjectured by Gromov.
\begin{theorem}\label{thm:hk-growth}
Let $(M^n,g)$ be a complete, connected, noncompact Riemannian manifold, with $n\geq3$. Suppose that
$${\rm Ric}_g\geq0, \qquad {\rm Scal}_g\geq2.
$$
Then there exists a positive constant $C=C(n)$
such that
\begin{equation}\label{eq:hk-growth}
    \operatorname{Vol}_g(B_R(x))\leq Ce^{\omega_{R^{2}}(x)}R^{n-2}
    \leq C(n)R^{n-2}
\end{equation}
for every $x\in M$ and every $R>0$.
\end{theorem}
\begin{proof}
We follow the heat kernel argument of Ge \cite{Ge26}. Firstly, suppose that $R\geq1$ and set $t=R^2$. By \eqref{eq:hk-volume},
$$\log{\rm Vol}_g(B_R(x))\leq \mathcal{H}_{R^2}(x)+C.$$
Recalling the definition of the normalized entropy, we have
$$\mathcal{H}_{R^2}(x)=\omega_{R^2}(x)+\frac m2\log(4\pi eR^2).$$
Proposition~\ref{prop:hk-omega} yields $\omega_{R^2}(x)\leq C(n).$ 
Consequently,
\begin{align}
    \log\operatorname{Vol}_g(B_R(x))
    &\leq \mathcal{H}_{R^2}(x)+C\notag\\
    &=\omega_{R^2}(x)
    +\frac m2\log(4\pi eR^2)+C\notag\\
    &\leq
    \frac m2\log(4\pi e)
    +m\log R+\omega_{R^2}(x)+C\notag\\
    &\leq m\log R+C(n).\notag
\end{align}
Exponentiating both sides, and $m=n-2$, we obtain
$${\rm Vol}_g(B_R(x))\leq C(n)R^{n-2}$$
for every $R\geq1$.

For $0<R<1$, the Bishop--Gromov volume comparison theorem gives
$${\rm Vol}_g(B_R(x))\leq|B_{n}|R^n.$$
Since $R^n\leq R^{n-2}$ whenever $0<R<1$, we conclude that
$${\rm Vol}_g(B_R(x))\leq|B_{n}|R^{n-2}.
$$
Combining the two cases and enlarging the
dimensional constant if necessary, we obtain
$${\rm Vol}_g(B_R(x)) \leq C(n)R^{n-2}$$
for every $x\in M$ and every $R>0$.
\end{proof}

\section{Entropy dissipation and asymptotic volume growth}\label{section3}
In Section~\ref{section2}, we established the volume growth estimate
$$\operatorname{Vol}_g(B_R(x))\leq C(n)R^{n-2}.$$
To determine the sharp asymptotic coefficient, we use
entropy dissipation to establish the following asymptotic
identity
\[
 \frac{\operatorname{Vol}_g(B_R(x))}{|B_{n-2}|R^{n-2}}
 =e^{\omega_{R^2}(x)}+o(1)
 \qquad\text{as }R\to\infty.
\]
Thus, it remains to obtain a sharp upper bound for
$\omega_t$ as $t\to\infty$.

Throughout this section, we retain the assumptions and notation
of Section~\ref{section2}. In particular,
\[
 \operatorname{Ric}_g\geq0,\qquad
 \operatorname{Scal}_g\geq2,\qquad m=n-2.
\]
Fix a point $o\in M$ and define the normalized
volume ratio by
\[
 \mathcal V_o(R)
 =\frac{\mu(B_R(o))}{|B_m|R^m}.
\]
By \eqref{eq:hk-volume}, we have
\begin{equation}\label{eq:ev-entropyvol}
 |\mathcal{H}_{t}(x)-\log V_t(x)|\leq C,
 \qquad V_t(x)=\mu(B_{\sqrt t}(x)).
\end{equation}
Consequently, we have
\begin{equation}\label{eq:ev-coarse}
 c\mathcal V_o(R)\leq e^{\omega_{R^2}(o)}
 \leq C\mathcal V_o(R).
\end{equation}
Our goal is to remove the dimensional constants in this comparison
as $R\to\infty$.

For $T>0$, set
$$
 u_T(y)=H_o(y,t),\qquad
 X=\nabla\log u_T,\qquad A=\nabla^2\log u_T,
$$
and define
$$
 I(T)=\int_M u_T|X|^2,\qquad
 a(T)=T\left(\int_M u_T|A|^2\right)^{1/2}.
$$
Here the derivatives act on the endpoint $y$, whereas those in the definition of $J_t(x)$ act on the starting point $x$.

\begin{lemma}
For every $T>0$, we have
\begin{equation}\label{eq:ev-fisher}
 \mathcal{H}_{T}'(o)=I(T)\leq \frac CT,\qquad
 I'(T)=-2\int_M u_T\bigl(|A|^2+\operatorname{Ric}(X,X)\bigr),
\end{equation}
where the second identity holds almost everywhere. In particular,
\begin{equation}\label{eq:ev-dyadic}
 \int_L^{2L}a(T)^2\,\frac{dT}{T}\leq C
 \qquad(L>0).
\end{equation}
Moreover, for every smooth function $f$ with compact support,
\begin{equation}\label{eq:ev-variance}
 2t|\nabla P_tf|^2
 \leq P_t(f^2)-(P_tf)^2
 \leq2tP_t|\nabla f|^2.
\end{equation}
\end{lemma}

\begin{proof}
Differentiating the entropy and integrating by parts gives
$$
 \mathcal{H}_{T}'(o)=-\int_M(\Delta u_T)\log u_T
        =\int_M\frac{|\nabla u_T|^2}{u_T}=I(T).
$$
The estimate $I(T)\leq \frac{C}{T}$ follows from
Lemma \ref{heat estimate} and \eqref{eq:hk-moment}.

Writing $f=\log u_T$, we have
$\partial_Tf=\Delta f+|\nabla f|^2$.
Bochner's formula therefore gives
$$
 (\partial_T-\Delta)(u_T|\nabla f|^2)
 =-2u_T\bigl(|\nabla^2f|^2+
              \operatorname{Ric}(\nabla f,\nabla f)\bigr).
$$
Integration yields the second identity in \eqref{eq:ev-fisher}.
For justification, test against a cutoff $\eta_R^2$ supported in $B_{2R}(o)$ with $|\nabla\eta_R|\leq \frac{C}{R}$. The boundary terms are controlled by
$$\frac CR\int u_T|X|^3+\frac CR\int\eta_Ru_T|A||X|.
$$
Integrating over a compact positive time interval, Young's inequality first gives finite dissipation. Cauchy--Schwarz then shows that both errors vanish as $R\to\infty$. Since
$\operatorname{Ric}\geq0$,
$$
 \int_L^{2L}a(T)^2\,\frac{dT}{T}
 \leq L\bigl(I(L)-I(2L)\bigr)\leq C.
$$

Finally, the semigroup identity
\[
 P_t(f^2)-(P_tf)^2
 =2\int_0^tP_r|\nabla P_{t-r}f|^2\,dr
\]
follows by differentiating $P_r((P_{t-r}f)^2)$.
Applying the gradient contraction
$$|\nabla P_rf|^2\leq P_r|\nabla f|^2$$
to the two time intervals gives \eqref{eq:ev-variance}.
\end{proof}
\begin{remark}
By approximation, \eqref{eq:ev-variance} also holds for the functions of polynomial growth used below. The first inequality, applied by duality to each directional derivative of $P_t$, also gives $J_t\leq n$ for all $t>0$.
\end{remark}

Fix $0<r<s$ and put $c=s-r$. Define
\[
 M_r(z)=\iint_{M\times M}
 \nabla_zH_{r}(z,x)\otimes\nabla_zH_{c}(z,y)
 \log H_{s}(x,y)\,d\mu(x)d\mu(y),
\]
and
\[
 K_s(z)=2\int_0^s M_r(z)\,dr.
\]
By symmetry, $M_{s-r}=M_r^{\mathsf T}$, so $K_s$ is symmetric.
On Euclidean space one has $K_s=g$.

\begin{lemma}\label{lem:ev-commute}
Let $u=u_T$, $j_s=\int_MuJ_s$ and
$\alpha=2(1-\log2)$. There exists $C_0=C_0(n)$ such that,
whenever $s\geq1$ and $T\geq C_0s$, we have $|K_s|\leq C$ and
\begin{align}
 \left|\int_Mu\Delta\omega_s-I(T)
       -\int_Mu\langle A,K_s\rangle\right|
 &\leq \frac CT\sqrt{\frac sT}(1+a(T)),
 \label{eq:ev-commute}\\
 \int_Mu|K_s|^2
 &\leq m+\alpha(j_s-m)
       +C\left(s^{-1/3}+\sqrt{\frac sT}\right).
 \label{eq:ev-ksnorm}
\end{align}
Moreover, for every $\tau\geq C_0s$,
\begin{equation}\label{eq:ev-kstrace}
 \left|\int_Mu_\tau(\operatorname{tr}K_s-J_s)\right|
 \leq C\sqrt{\frac s\tau}.
\end{equation}
The first estimate is understood whenever $a(T)<\infty$.
\end{lemma}

\begin{proof}
Write $h=H_{r}(z,x)$, $k=H_{c}(z,y)$ and $\ell=\log H_{s}(x,y)$. Consider the probability measure
\[
 d\mathbb P=u(z)hk\,d\mu(z)d\mu(x)d\mu(y)
\]
and denote the corresponding expectation by $\mathbb E$. Put
\[
 D=1+\frac{d(o,z)}{\sqrt T}
     +\frac{d(z,x)}{\sqrt r}
     +\frac{d(z,y)}{\sqrt c}.
\]
By \eqref{eq:hk-moment}, $\mathbb E e^{bD^2}\leq C$ for some
$b>0$. The logarithmic gradient estimate gives
\[
 \left|\log\frac{u(x)}{u(z)}\right|
 \leq C\sqrt{\frac rT}\,D^2.
\]
Taking $C_0$ sufficiently large, we obtain, for each fixed $N$,
\begin{equation}\label{eq:ev-weight}
 \mathbb E\left[D^N
 \left|\frac{u(x)}{u(z)}-1\right|^2\right]\leq C_N\frac rT.
\end{equation}
Thus replacing $u(z)$ by $u(x)$ in an integral with integrand
bounded by $D^NF(z)$ costs at most
$C_N\sqrt{r/T}\|F\|_{L^2(u)}$.

Since $\int\nabla_zk\,d\mu(y)=0$, we may replace $\ell$ in
$M_r$ by $\log(H_{s}(x,y)V_s(z))$. By the Gaussian bounds and
volume doubling, its absolute value is at most $CD^2$.
Consequently,
\[
 |M_r|\leq\frac C{\sqrt{rc}},\qquad |K_s|\leq C.
\]

Regard $X$ as a first-order differential operator. The kernel of
$[X,P_s]$ is
\[
 C_s(x,y)=X_xH_{s}(x,y)+\operatorname{div}_y(H_{s}(x,y)X(y)).
\]
Integration by parts gives
\begin{equation}\label{eq:ev-Xomega}
 X\omega_s=P_s\operatorname{div}X-\int_M C_s(x,y)\ell\,d\mu(y).
\end{equation}
Differentiating $P_rXP_{s-r}$ in $r$ yields
\[
 C_s(x,y)=\int_0^s\!\!\int_M
 \left(2A(\nabla h,\nabla k)
 +h\langle\nabla\operatorname{div}X,\nabla k\rangle\right)
 \,d\mu(z)\,dr.
\]
Indeed, this follows from the integration by parts identity
\[
 \int(fX\Delta g-\Delta f\,Xg)
 =\int\left(2A(\nabla f,\nabla g)
 +f\langle\nabla\operatorname{div}X,\nabla g\rangle\right).
\]
The heat kernel estimates justify these identities by testing
against compactly supported functions and passing to the limit
with distance cutoffs.

By Lemma \ref{heat estimate}, we have
\[
 |\operatorname{div}X|\leq CT^{-1}D^N,\qquad
 |\nabla\operatorname{div}X|
 \leq CT^{-3/2}D^N(1+T|A|),
\]
for some fixed $N$. Using \eqref{eq:ev-Xomega} and
$\int u\Delta\omega_s=-\int uX\omega_s$, we move the weight
by \eqref{eq:ev-weight}. The first term gives
$-\int u\operatorname{div}X=I(T)$ up to an error
$CT^{-1}\sqrt{s/T}$. The term containing $A$ gives
$\int u\langle A,K_s\rangle$ with error bounded by
\[
 C\|A\|_{L^2(u)}
 \int_0^s\frac{\sqrt{r/T}}{\sqrt{rc}}\,dr
 \leq \frac{Ca(T)}T\sqrt{\frac sT}.
\]
The remaining term is bounded by
\[
 CT^{-3/2}(1+a(T))\int_0^s c^{-1/2}\,dr.
\]
This proves \eqref{eq:ev-commute}.

Moving $u_\tau(z)$ to $u_\tau(x)$ and using
\[
 \int_M\langle\nabla h,\nabla k\rangle\,d\mu(z)
 =-\partial_sH_{s}(x,y),
\]
we obtain
\[
 \int u_\tau\operatorname{tr}K_s
 =2s\iint u_\tau(x)H_{s}(x,y)
 |\nabla_y\log H_{s}(x,y)|^2\,d\mu(x)d\mu(y)
 +O(\sqrt{s/\tau}).
\]
Moving the weight from $x$ to $y$ and using symmetry proves
\eqref{eq:ev-kstrace}.

By symmetry, it suffices to consider $r\leq s/2$.
For fixed $z$, define
\[
 \bar\ell(x)=\int k\ell\,d\mu(y),\qquad
 b(y)=\int\nabla_z h\,(\ell-\bar\ell)\,d\mu(x).
\]
Since $\int kb=0$, the first inequality in
\eqref{eq:ev-variance} and gradient contraction give
\[
 2c|M_r(z)|^2
 \leq\int k|b|^2
 \leq\iint hk|\nabla_x\ell-\nabla_x\bar\ell|^2.
\]
Here the parameter $z$ is fixed when applying the semigroup
inequalities. Since the mean minimizes the squared distance,
putting $q=r/s$ yields
\[
 2c|M_r(z)|^2
 \leq\iint hk
 \left|\nabla_x\log H_{s}(x,y)
       -q\nabla_x\log H_{r}(x,z)\right|^2.
\]
Integrate against $u(z)$ and move the weight to $u(x)$.
Expanding the square and using
$\int k\nabla_xH_{r}(x,z)\,d\mu(z)=\nabla_xH_{s}(x,y)$ gives
\[
 4s^2\int u|M_r|^2
 \leq\frac{1-2q}{1-q}j_s
     +\frac q{1-q}j_r+C\sqrt{s/T},
 \qquad j_r=\int uJ_r.
\]
Both coefficients are nonnegative and sum to one.
By Jensen's inequality, symmetry and
$J_r\leq m+Cr^{-1/3}$,
\begin{align*}
 \int u|K_s|^2
 &\leq2\int_0^{1/2}4s^2\int u|M_{qs}|^2\,dq\\
 &\leq m+2(j_s-m)\int_0^{1/2}\frac{1-2q}{1-q}\,dq
       +C(s^{-1/3}+\sqrt{s/T}).
\end{align*}
Since the coefficient of $j_s-m$ equals $2(1-\log2)$,
the proof is complete.
\end{proof}

\begin{prop}
Suppose that
\[
 \limsup_{R\to\infty}\mathcal V_o(R)>0.
\]
Set
\[
 \delta=\frac18,\qquad s=T^\delta,\qquad
 j(T)=\int_Mu_TJ_s,\qquad L_T=TA+\frac12K_s.
\]
Then, for sufficiently large $T_0$,
\begin{equation}\label{eq:ev-diss}
 \int_{T_0}^\infty
 \left(\int_Mu_T|L_T|^2+|m-j(T)|\right)\frac{dT}{T}<\infty.
\end{equation}
\end{prop}

\begin{proof}
Consider the two entropy quantities
\[
 W(T)=\omega_T(o)+TI(T)-\frac m2,\qquad
 B(T)=P_T\omega_s(o).
\]
By \eqref{eq:ev-fisher},
\[
 TW'(T)=2TI(T)-\frac m2
 -2T^2\int u_T\bigl(|A|^2+\operatorname{Ric}(X,X)\bigr).
\]
On the other hand, using $s'=\frac{\delta s}{T}$ and
\eqref{eq:hk-evolution}, we obtain
\[
 B'(T)=(1+s')\int u_T\Delta\omega_s
       +\frac{\delta}{2T}(j(T)-m).
\]
Lemma~\ref{lem:ev-commute} therefore gives
\[
 TB'=TI+T\int u_T\langle A,K_s\rangle
 +\frac\delta2(j(T)-m)
 +O\left(\sqrt{s/T}(1+a(T))\right).
\]
Combining these identities and completing the square,
\begin{align*}
 T(W-2B)'
 &\leq-2\int u_T|L_T|^2
 +\frac12\left(\int u_T|K_s|^2-m\right)\\
 &\qquad+\delta(m-j(T))+C\sqrt{s/T}(1+a(T))\\
 &\leq-2\int u_T|L_T|^2
 -\left(\frac\alpha2-\delta\right)|m-j(T)|
 +\mathcal E(T),
\end{align*}
where we used $(j(T)-m)_+\leq Cs^{-1/3}$ and set
\[
 \mathcal E(T)=C\left(s^{-1/3}+\sqrt{s/T}(1+a(T))\right).
\]
Since $\alpha/2-\delta=1-\log2-1/8>0$, both dissipation
terms have strictly negative coefficients. Moreover,
\eqref{eq:ev-dyadic} and Cauchy--Schwarz imply
\[
 \int_L^{2L}\mathcal E(T)\frac{dT}{T}
 \leq C(L^{-1/24}+L^{-7/16}).
\]
Summing over dyadic intervals shows that
$\int_{T_0}^\infty\mathcal E(T)\,dT/T<\infty$.

By hypothesis, there exists $T_i\to\infty$ such that
$\mathcal V_o(\sqrt{T_i})$ is bounded away from zero.
Thus \eqref{eq:ev-coarse} bounds $\omega_{T_i}(o)$ from below,
while \eqref{eq:hk-omega-bound} gives $B(T_i)\leq C$.
Consequently $(W-2B)(T_i)$ is bounded from below.
Integrating the differential inequality from $T_0$ to $T_i$
and letting $i\to\infty$ proves \eqref{eq:ev-diss}.
\end{proof}

We first extract the scalar consequence of the dissipation estimate.
For every $0<l<h<\infty$,
\begin{equation}\label{eq:ev-test}
 \int_l^h\sup_{\tau\in[l,h]}
 \left|\int_Mu_{S\tau}
 \left(St\Delta\log u_{St}+\frac m2\right)\right|dt
 \longrightarrow0
\end{equation}
as $S\to\infty$. Indeed, putting $T=St$ and $s=T^\delta$,
we have
\[
 T\Delta\log u_T+\frac m2
 =\operatorname{tr}L_T+\frac12(m-J_s)
 +\frac12(J_s-\operatorname{tr}K_s).
\]
The last term is controlled by \eqref{eq:ev-kstrace}.
For the first two terms, \eqref{eq:ev-diss} and
\[
 \int u_T|m-J_s|\leq|m-j(T)|+Cs^{-1/3}
\]
give convergence to zero in the integrated $L^1(u_T)$ norm.
On $B_{D\sqrt S}(o)$, Gaussian comparison gives
$u_{S\tau}\leq C(D,l,h)u_T$. Outside this ball,
Lemma \ref{heat estimate} bounds
$T|\Delta\log u_T|$ by a polynomial in $1+d(o,\cdot)/\sqrt S$.
The Gaussian tails are therefore uniformly small as $D\to\infty$.
This proves \eqref{eq:ev-test}.

\begin{prop}\label{prop:ev-radial}
Suppose that $R_i\to\infty$ and
\[
 \mathcal V_o(R_i)\to v>0,\qquad
 \omega_{R_i^2}(o)\to\ell.
\]
Let $(Y,d_Y,\nu,o_\infty)$ be any pointed measured
Gromov--Hausdorff limit of
\[
 (M,R_i^{-1}d,R_i^{-m}\mu,o).
\]
Then the limiting heat kernel satisfies
\begin{equation}\label{eq:ev-exactkernel}
 H_{t}^Y(o_\infty,y)
 =e^{-\ell}(4\pi t)^{-m/2}
 \exp\left(-\frac{d_Y(o_\infty,y)^2}{4t}\right).
\end{equation}
In particular,
\begin{equation}\label{eq:ev-exactvolume}
 \nu(B_r(o_\infty))=e^\ell|B_{m}|r^m
 \qquad\text{for every }r>0,
\end{equation}
and hence $v=e^\ell$. Here $|B_{m}|$ is the volume of the Euclidean unit $m$-ball.
\end{prop}

\begin{proof}
Write $\mu_i=R_i^{-m}\mu$ and let
$v_t^i=R_i^mp_{R_i^2t}(o,\cdot)$ be the rescaled heat kernel.
The entropy satisfies
\begin{equation}\label{eq:ev-scale}
 \mathcal{H}_{t}^i(o)=\mathcal{H}_{R_i^2t}(o)-m\log R_i,\qquad
 \omega_t^i(o)=\omega_{R_i^2t}(o).
\end{equation}
The rescaled unit ball masses converge to $|B_{m}|v>0$.
By measured compactness and heat kernel convergence
\cite[Theorem~3.3]{AHT18}, the kernels $v_t^i$ converge locally
uniformly to $v_t=H_{t}^Y(o_\infty,\cdot)$ along the chosen
subsequence. Gaussian bounds give convergence of the first and
second moments of their logarithms on compact positive time
intervals.

Define
\[
 b_t^i=-\log v_t^i-\frac m2\log(4\pi t),\qquad
 B_i(t,\tau)=\int v_\tau^ib_t^i\,d\mu_i,
\]
and denote their limits by $b_t$ and $B(t,\tau)$.
By integration by parts and \eqref{eq:ev-test},
\begin{align}
 \partial_\tau B_i(t,\tau)
 =\int v_\tau^i\Delta_i b_t^i\,d\mu_i =\int v_\tau^i
   \langle\nabla_i b_\tau^i,\nabla_i b_t^i\rangle\,d\mu_i
 \longrightarrow\frac m{2t}.
 \label{eq:ev-cross}
\end{align}
The convergence holds in $L^1$ in $t$, uniformly in $\tau$ on
compact positive time intervals. In particular,
\[
 I_i(t):=\int v_t^i|\nabla_i b_t^i|^2\,d\mu_i
 \longrightarrow\frac m{2t}
 \quad\text{in }L^1_{\mathrm{loc}}.
\]
Since
\[
 B_i(t,t)=\omega_{R_i^2t}(o)+\frac m2,\qquad
 \frac{d}{dt}B_i(t,t)=I_i(t)-\frac m{2t},
\]
we obtain $B(t,t)=\ell+\frac{m}{2}$. Integrating
\eqref{eq:ev-cross} from $t$ to $\tau$ now gives
\begin{equation}\label{eq:ev-meanb}
 B(t,\tau)=\ell+\frac{m\tau}{2t}.
\end{equation}

The heat equation yields
\[
 \partial_tb_t^i=\Delta_i b_t^i
 -|\nabla_i b_t^i|^2-\frac m{2t}.
\]
Consequently, in distributions on $(0,\infty)^2$,
\[
 \int v_\tau^i|\nabla_i b_t^i|^2\,d\mu_i
 =\partial_\tau B_i-\partial_tB_i-\frac m{2t}
 \longrightarrow\frac{m\tau}{2t^2}.
\]
Consider the nonnegative quantity
\[
 D_i(t,\tau)=\int v_\tau^i
 |t\nabla_i b_t^i-\tau\nabla_i b_\tau^i|^2\,d\mu_i.
\]
Expanding the square gives
\[
 D_i=t^2\left(\partial_\tau B_i-\partial_tB_i-\frac m{2t}\right)
 +\tau^2I_i(\tau)-2t\tau\partial_\tau B_i.
\]
By \eqref{eq:ev-cross} and \eqref{eq:ev-meanb}, its distributional
limit is $m\tau/2+m\tau/2-m\tau=0$. Nonnegativity implies
$D_i\to0$ in $L^1_{\mathrm{loc}}$.

Applying the second inequality in \eqref{eq:ev-variance},
\[
 \operatorname{Var}_{v_\tau^i\mu_i}
 (tb_t^i-\tau b_\tau^i)\leq2\tau D_i(t,\tau).
\]
Passing to the limit using convergence of the first and second
moments, the limiting variance vanishes. By continuity, positivity
of the heat kernel and \eqref{eq:ev-meanb},
\[
 tb_t(y)-\tau b_\tau(y)
 =tB(t,\tau)-\tau B(\tau,\tau)
 =(t-\tau)\ell.
\]
The two-sided Gaussian estimates \cite[Theorem~1.1]{JLZ16} give
\[
 \lim_{\tau\downarrow0}\tau b_\tau(y)
 =\frac{d_Y(o_\infty,y)^2}{4}.
\]
Letting $\tau\rightarrow0$ therefore proves
\[
 b_t(y)=\ell+\frac{d_Y(o_\infty,y)^2}{4t},
\]
which is precisely \eqref{eq:ev-exactkernel}.

Since the limiting heat kernel has total mass one,
\[
 \int_Y e^{-\lambda d_Y(o_\infty,y)^2}\,d\nu(y)
 =e^\ell\left(\frac{\pi}{\lambda}\right)^{m/2}
 =e^\ell\int_{\mathbb R^m}e^{-\lambda|z|^2}\,dz
\]
for every $\lambda>0$. By uniqueness of the Laplace transform,
the pushforwards of $\nu$ and $e^\ell\mathcal L^m$ under the
respective squared distance functions coincide. Hence
\[
 \nu(B_r(o_\infty))=e^\ell|B_{m}|r^m
 \qquad(r>0).
\]
In particular, the limiting spheres have zero measure.
Measured convergence at radius one gives
$|B_{m}|v=e^\ell|B_{m}|$, completing the proof.
\end{proof}

\begin{theorem}\label{thm:ev-fixed}
For every fixed $o\in M$,
\begin{equation}\label{eq:ev-difference}
 \lim_{R\to\infty}
 \left(\frac{\mu(B_R(o))}{|B_{m}|R^m}
       -e^{\omega_{R^2}(o)}\right)=0.
\end{equation}
In particular,
\begin{equation}\label{eq:ev-limsup}
 \displaystyle
 \limsup_{R\to\infty}\frac{\mu(B_R(o))}{R^m}
 =|B_{m}|\exp\left(\limsup_{t\to\infty}\omega_t(o)\right).
\end{equation}
\end{theorem}

\begin{proof}
Given any sequence $R_i\to\infty$, the volume growth bound allows
us to pass to a subsequence such that
$\mathcal V_o(R_i)\to v\geq0$.

If $v=0$, then \eqref{eq:ev-coarse} gives
$e^{\omega_{R_i^2}(o)}\to0$.
If $v>0$, the same estimate allows us to pass to a further
subsequence with $\omega_{R_i^2}(o)\to\ell\in\mathbb R$.
Proposition~\ref{prop:ev-radial} gives $v=e^\ell$.

Thus every sequence admits a subsequence along which the
difference in \eqref{eq:ev-difference} tends to zero.
This proves \eqref{eq:ev-difference}, and taking upper limits
gives \eqref{eq:ev-limsup}.
\end{proof}

\section{The sharp asymptotic volume growth estimate}\label{section4}
In Section \ref{section3}, we reduced the sharp volume growth
problem to estimating the normalized heat entropy $\omega_t$.
The aim of this section is to replace the dimensional
constant $C(n)$ in $\eqref{eq:hk-omega-bound}$ by the sharp asymptotic bound
\[
 \limsup_{t\to\infty}\sup_{x\in M}\omega_t(x)
 \leq\log(4\pi).
\]
Combined with Theorem~3.6, this yields the optimal
asymptotic volume growth coefficient.

Throughout this section, we retain the assumptions and notation
of Section~\ref{section2}. In particular,
\[
 \operatorname{Ric}_g\geq0,\qquad
 \operatorname{Scal}_g\geq2,\qquad m=n-2.
\]
By Theorem~\ref{thm:ev-fixed}, for every fixed $o\in M$,
\begin{equation}\label{eq:sharp-reduction}
 \limsup_{R\to\infty}
 \frac{\mu(B_R(o))}{|B_{m}|R^m}
 =\exp\left(\limsup_{t\to\infty}\omega_t(o)\right).
\end{equation}
Thus the problem of determining the sharp volume coefficient
reduces to estimating the normalized heat entropy.

Set
\[
 F(t)=\sup_{x\in M}\omega_t(x),\qquad
 \Lambda=\limsup_{t\to\infty}F(t).
\]
By \eqref{eq:hk-propagate}, for $t\geq b\geq1$,
\[
 F(t)+Ct^{-1/3}\leq F(b)+Cb^{-1/3}.
\]
Consequently, $F(t)+Ct^{-1/3}$ is nonincreasing and
$\Lambda\in[-\infty,\infty)$.

Our goal is to prove
\begin{equation}\label{eq:sharp-entropy-goal}
 \Lambda\leq\log(4\pi).
\end{equation}
We first identify $e^\Lambda$ with the density of a Euclidean
limit. We then estimate this density by the area of a
two-dimensional factor.

For a metric measure space $(Y,d_Y,\nu)$ equipped with a heat
kernel $H_{t}^Y$, we use the same normalization as before,
\[
 \omega_t^Y(y)
 =-\int_YH_{t}^Y(y,z)\log H_{t}^Y(y,z)\,d\nu(z)
 -\frac m2\log(4\pi et).
\]
The normalization always uses the fixed integer $m=n-2$.

\begin{prop}\label{prop:ev-max}
Suppose that $\Lambda>-\infty$. Let $R_i\to\infty$ and
$o_i\in M$ satisfy
\[
 \omega_{R_i^2}(o_i)\longrightarrow\Lambda.
\]
Then the rescaled spaces
\[
 (M,R_i^{-1}d,R_i^{-m}\mu,o_i)
\]
admit a pointed measured Gromov--Hausdorff subsequential limit
$(Y,d_Y,\nu,p)$. Every such limit satisfies
\begin{align}
 \omega_t^Y(y)&=\Lambda
 &&\text{for all }y\in Y,\quad 0<t<1,
 \label{eq:ev-flat-entropy}\\
 \nu&=e^\Lambda\mathcal H^m.
 \label{eq:ev-max-meas}
\end{align}
Moreover, there exist points $y_j\in M$ and scales
$L_j\to\infty$ such that
\begin{equation}\label{eq:ev-euclidean-limit}
 (M,L_j^{-1}d,L_j^{-m}\mu,y_j)
 \longrightarrow
 (\mathbb R^m,|\cdot|,e^\Lambda\mathcal L^m,0).
\end{equation}
\end{prop}

\begin{proof}
Write $d_i=R_i^{-1}d$ and $\mu_i=R_i^{-m}\mu$.
By \eqref{eq:ev-entropyvol} and the convergence of the entropy,
\[
 0<c\leq\mu_i(B_1^{d_i}(o_i))\leq C.
\]
Bishop--Gromov comparison and measured compactness therefore give
a subsequential limit $(Y,d_Y,\nu,p)$ satisfying the
$\mathrm{RCD}(0,n)$ condition.

By heat kernel convergence \cite[Theorem~3.3]{AHT18}, the Gaussian
bounds and \eqref{eq:ev-scale},
\[
 \omega_1^Y(p)
 =\lim_{i\to\infty}\omega_{R_i^2}(o_i)=\Lambda.
\]
For every $y\in Y$ and $t>0$, choose points $y_i\to y$.
The definition of $\Lambda$ gives
\[
 \omega_t^Y(y)
 =\lim_{i\to\infty}\omega_{R_i^2t}(y_i)
 \leq\Lambda.
\]
On the other hand, applying \eqref{eq:hk-propagate} at times
$R_i^2t$ and $R_i^2$, where $0<t<1$, yields
\[
 \omega_{R_i^2}(o_i)
 \leq P_{R_i^2(1-t)}\omega_{R_i^2t}(o_i)
 +CR_i^{-2/3}(t^{-1/3}-1).
\]
Passing to the limit gives
\[
 \Lambda\leq
 \int_YH_{1-t}^Y(p,y)\omega_t^Y(y)\,d\nu(y)
 \leq\Lambda.
\]
The passage to the limit follows from the Gaussian bounds and
the estimate
\[
 |\omega_t^i(y)|
 \leq C_t+n\log(1+d_i(o_i,y)),
\]
which follows from volume doubling and \eqref{eq:ev-entropyvol}.

Since the heat kernel is strictly positive and
$\omega_t^Y$ is continuous, equality in the preceding average
implies $\omega_t^Y\equiv\Lambda$. This proves
\eqref{eq:ev-flat-entropy}.

Applying \eqref{eq:ev-entropyvol} on the limit space at time
$t=r^2$, we obtain
\begin{equation}\label{eq:ev-mass-comparison}
 cr^m\leq\nu(B_r(y))\leq Cr^m
 \qquad(y\in Y,\ 0<r<1),
\end{equation}
where the constants may depend on $\Lambda$.

By the rectifiability theorem of Mondino--Naber \cite{MN19}
and \cite[Theorem~3.7]{AHT18}, almost every point of $Y$ is
regular. Fix such a point $y$. By \eqref{eq:ev-mass-comparison},
after passing to a subsequence we have
\[
 (Y,r_j^{-1}d_Y,r_j^{-m}\nu,y)
 \longrightarrow
 (\mathbb R^k,|\cdot|,\theta\mathcal L^k,0)
\]
for some $r_j\downarrow0$, $1\leq k\leq n$ and
$0<\theta<\infty$.

The heat kernel on this Euclidean limit, with respect to
$\theta\mathcal L^k$, is
\[
 H_{t}(x,z)=\frac1{\theta(4\pi t)^{k/2}}
 \exp\left(-\frac{|x-z|^2}{4t}\right).
\]
A direct computation gives
\[
 \mathcal{H}_{t}(0)=\log\theta+\frac k2\log(4\pi et).
\]
Using entropy convergence once more, we obtain
\[
 \Lambda
 =\lim_{j\to\infty}\omega_{r_j^2t}^Y(y)
 =\log\theta+\frac{k-m}{2}\log(4\pi et)
\]
for every $t>0$. Comparing two distinct times gives
\[
 k=m,\qquad \theta=e^\Lambda.
\]
In particular,
\[
 \lim_{r\downarrow0}
 \frac{\nu(B_r(y))}{|B_{m}|r^m}=e^\Lambda
 \qquad\text{for }\nu\text{-almost every }y\in Y.
\]
The two-sided volume comparison \eqref{eq:ev-mass-comparison}
implies that $\nu$ and $\mathcal H^m$ are mutually absolutely
continuous, by the standard covering argument.
The density formula \cite[Theorem~4.1]{AHT18} now gives
\[
 \nu=e^\Lambda\mathcal H^m.
\]

At the regular point $y$, we have
\[
 (Y,r_j^{-1}d_Y,r_j^{-m}\nu,y)
 \longrightarrow
 (\mathbb R^m,|\cdot|,e^\Lambda\mathcal L^m,0).
\]
For each fixed $j$, choose $i=i(j)$ sufficiently large and
a point $y_j\in M$ approximating $y$ such that the measured
Gromov--Hausdorff error after the additional rescaling by
$r_j^{-1}$ is less than $1/j$ on the ball of radius $j$.
We may also require
\[
 L_j=R_{i(j)}r_j\geq j.
\]
Since the resulting distance and measure are precisely
$L_j^{-1}d$ and $L_j^{-m}\mu$, respectively, the diagonal
sequence satisfies \eqref{eq:ev-euclidean-limit}.
\end{proof}


\begin{lemma}\label{lem:ev-density-surface}
Let $(N_i^n,h_i,p_i)$ be a sequence of complete Riemannian
manifolds without boundary satisfying
\[
 \operatorname{Ric}_{h_i}\geq0,\qquad
 \operatorname{Scal}_{h_i}\geq2,\qquad
 \inf_i\operatorname{Vol}_{h_i}(B_1(p_i))>0.
\]
Suppose that
\[
 (N_i,d_{h_i},p_i)
 \longrightarrow
 (\mathbb R^m\times Z,(0,z))
\]
in the pointed Gromov--Hausdorff sense, where $m=n-2$.
Then
\begin{equation}\label{eq:ev-area}
 \mathcal H^2(Z)\leq4\pi.
\end{equation}
\end{lemma}

\begin{proof}
By  \cite[Theorem~1.1(2)]{WXZZ24}, $Z$ is
a closed Alexandrov surface of nonnegative curvature,
homeomorphic to $S^2$ or $\mathbb{RP}^2$.
By noncollapsed volume convergence
\cite[Theorem~1.2]{DPG18}, the limiting measure is
\[
 \mathcal H^n=\mathcal L^m\otimes\mathcal H^2_Z.
\]
The product identity follows from the area formula in
rectifiable charts of $Z$.

Our main task is to prove that the Gaussian curvature measure
$\kappa_Z$ satisfies
\begin{equation}\label{eq:ev-curvature-measure}
 \kappa_Z\geq\mathcal H^2_Z.
\end{equation}

By the splitting theorem \cite{Gig26}, the factor $Z$,
equipped with its area measure, satisfies
$\mathrm{RCD}(0,2)$.

We use the conformal coordinates of Lytchak--Stadler
\cite[Lemma~3.1 and Sections~4--6]{LS23}.
Outside a finite set, every point of $Z$ admits a neighborhood
parametrized by a planar disk $D$ in which
\[
 d\mathcal H^2_Z=f^2\,dz,\qquad
 \langle\nabla_Zv,\nabla_Zw\rangle
 =a\,\nabla_0v\cdot\nabla_0w,
 \qquad a=f^{-2}\in L^\infty_{\mathrm{loc}}(D).
\]
Here $\nabla_0$ and $\Delta_0$ denote the Euclidean gradient
and Laplacian on $D$.

Since $af^2=1$, the Dirichlet energy is conformally invariant.
In particular, every planar harmonic polynomial is harmonic
on the corresponding neighborhood of $Z$. Its lift to the
product is also harmonic by tensorization of the Dirichlet
energy \cite[Theorem~3.4]{APS15}.

Let $v$ be a real harmonic polynomial and $w$ a harmonic
conjugate. Put
\[
 q=a|\nabla_0v|^2.
\]
On a relatively compact coordinate neighborhood, choose
$C>0$ such that $C^2\geq\operatorname*{ess\,sup}q$.
Consider the $n$ harmonic functions
\[
 H=(Cx_1,\ldots,Cx_m,v,w).
\]
By the Cauchy--Riemann equations, their gradient Gram matrix is
\[
 G=(\langle\nabla H^j,\nabla H^k\rangle)_{j,k=1}^n
   =\operatorname{diag}(C^2I_m,qI_2).
\]
Consequently,
\begin{equation}\label{eq:ev-gram-limit}
 \frac12\operatorname{tr}G=\frac{mC^2}{2}+q,
 \qquad \lambda_{\min}(G)=q.
\end{equation}

On a smaller coordinate ball, approximate the components of
$H$ by harmonic functions $H_i$ on $N_i$.
By Ambrosio--Honda
\cite[Corollary~4.12 and Theorem~4.6]{AH18}, we may arrange
strong local $H^{1,2}$ convergence. Interior estimates for
harmonic functions give uniform local gradient bounds.
Thus the corresponding Gram matrices converge strongly in
local $L^2$.

Define
\[
 G_i=(\langle\nabla H_i^j,\nabla H_i^k\rangle)_{j,k=1}^n,
 \qquad S_i=\frac12\operatorname{tr}G_i.
\]
Summing Bochner's formula over the $n$ harmonic functions,
we obtain
\begin{align}
 \Delta_{h_i}S_i
 &=\sum_{j=1}^n
 \left(|\nabla^2H_i^j|^2+
 \operatorname{Ric}_{h_i}(\nabla H_i^j,\nabla H_i^j)\right)
 \notag\\
 &\geq\lambda_{\min}(G_i)\operatorname{Scal}_{h_i}
 \geq2\lambda_{\min}(G_i).
 \label{eq:ev-bochner-surface}
\end{align}
Indeed, if $B_i$ is the matrix whose columns are
$\nabla H_i^j$ in an orthonormal frame, then
$G_i=B_i^{\mathsf T}B_i$ and
\[
 B_iB_i^{\mathsf T}\geq\lambda_{\min}(G_i)I_n.
\]
Taking the trace against the nonnegative Ricci tensor proves
the first inequality.

To pass to the limit, also approximate the harmonic coordinate
map
\[
 P=(x_1,\ldots,x_m,z_1,z_2)
\]
by harmonic maps $P_i$.
For a nonnegative smooth function $\xi$ compactly supported
in the coordinate image of a smaller ball, the functions
$\xi(P_i)$ are admissible test functions for large $i$.
Indeed, local uniform convergence of $P_i$ ensures that they
vanish on a collar of the boundary.

The chain rule and strong convergence of the Gram matrices give
\[
 \Delta_{h_i}\xi(P_i)
 =\sum_{j,k}\partial_{jk}\xi(P_i)
 \langle\nabla P_i^j,\nabla P_i^k\rangle
 \longrightarrow\Delta_x\xi+a\Delta_0\xi
\]
strongly in local $L^2$.
Testing \eqref{eq:ev-bochner-surface} against $\xi(P_i)$
and using \eqref{eq:ev-gram-limit}, we obtain
\[
 \int\left(\frac{mC^2}{2}+q\right)
 (\Delta_x\xi+a\Delta_0\xi)f^2\,dx\,dz
 \geq2\int q\xi f^2\,dx\,dz.
\]
Taking $\xi(x,z)=\eta(x)\psi(z)$ with
$\eta,\psi\geq0$ and $\int\eta\,dx=1$, we conclude that
\[
 \int_Da|\nabla_0v|^2\Delta_0\psi\,dz
 \geq2\int_D|\nabla_0v|^2\psi\,dz.
\]
Therefore,
\begin{equation}\label{eq:ev-density-harmonic}
 \Delta_0(a|\nabla_0v|^2)\geq2|\nabla_0v|^2
\end{equation}
in the distributional sense for every harmonic polynomial $v$.

We follow the analytic argument in the proof of
\cite[Corollary~5.2]{LS23}.
Let $a_\varepsilon=a*\rho_\varepsilon$ be a smooth
mollification on a relatively compact subdisk.
Applying \eqref{eq:ev-density-harmonic} to translated harmonic
polynomials and averaging over the translations gives
\[
 \Delta_0(a_\varepsilon|\nabla_0v|^2)
 \geq2|\nabla_0v|^2.
\]

Fix a point and write $b=a_\varepsilon$ and
$e=\nabla_0a_\varepsilon$ at this point.
Choose a unit vector $u$ and a symmetric trace-free matrix
$A$ satisfying
\[
 Au=-\frac{e}{2b},\qquad |A|^2=2|Au|^2.
\]
There exists a harmonic quadratic polynomial $v$ with
$\nabla_0v=u$ and $\nabla_0^2v=A$ at the chosen point.
Expanding the preceding differential inequality yields
\begin{align}
 2\leq\Delta_0a_\varepsilon
       +4e\cdot Au+2b|A|^2=\Delta_0a_\varepsilon
   -\frac{|\nabla_0a_\varepsilon|^2}{a_\varepsilon}.\notag
\end{align}
Hence
\[
 \Delta_0\log a_\varepsilon
 \geq\frac2{a_\varepsilon}.
\]
By Jensen's inequality,
\[
 \frac1{a_\varepsilon}
 \leq\left(\frac1a\right)*\rho_\varepsilon.
\]
Since $a^{-1}=f^2\in L^1_{\mathrm{loc}}$, the reciprocals
are locally uniformly integrable. The same holds for the
logarithms because $a$ is locally bounded.
Passing to the limit gives
\[
 \Delta_0\log a\geq\frac2a,
 \qquad\text{or equivalently}\qquad
 -\Delta_0\log f\geq f^2.
\]

Using the canonical representative of the conformal factor
in \cite[Section~6.2 and Lemma~6.3]{LS23}, the curvature
measure formula \cite[Proposition~7.5]{Tro23} gives
\[
 \kappa_Z=-\Delta_0\log f\geq f^2\,dz
 =d\mathcal H^2_Z.
\]
The omitted finite set has zero area, and $\kappa_Z$ is
nonnegative everywhere by the Alexandrov curvature bound
\cite[Theorem~3.2]{AB16}. Thus \eqref{eq:ev-curvature-measure}
holds globally.

Finally, the Gauss--Bonnet formula for surfaces of bounded
integral curvature gives
\[
 \mathcal H^2(Z)
 \leq\kappa_Z(Z)
 =2\pi\chi(Z)
 \leq4\pi.
\]
For the nonorientable case one may apply Gauss--Bonnet to
the orientation double cover.
\end{proof}

We now relate the area estimate of
Lemma~\ref{lem:ev-density-surface} to the density appearing in
Proposition~\ref{prop:ev-max}.

\begin{prop}\label{prop:ev-density}
Let $(M_i^n,g_i,p_i)$ be complete Riemannian manifolds
without boundary satisfying
\[
 \operatorname{Ric}_{g_i}\geq0,\qquad
 \operatorname{Scal}_{g_i}\geq2.
\]
Write $d_i=d_{g_i}$ and $\mu_i=\operatorname{Vol}_{g_i}$.
Suppose that $R_i\to\infty$ and
\begin{equation}\label{eq:ev-density-assumption}
 (M_i,R_i^{-1}d_i,R_i^{-m}\mu_i,p_i)
 \longrightarrow
 (\mathbb R^m,|\cdot|,\theta\mathcal L^m,0)
\end{equation}
in the pointed measured Gromov--Hausdorff sense, where
$m=n-2$ and $0<\theta<\infty$. Then
\begin{equation}\label{eq:ev-density-bound}
 \theta\leq4\pi.
\end{equation}
\end{prop}

\begin{proof}
The idea is to construct harmonic maps approximating the
Euclidean projection and estimate the volume of the inverse
images of unit balls.

By \cite[Proposition~2.2 and Remark~2.3]{Ant26}, applied on
the rescaled manifolds and then returning to the original
scale, there exist harmonic maps
\[
 F_i=(F_i^1,\ldots,F_i^m):
 B_{4R_i}(p_i)\longrightarrow\mathbb R^m
\]
with $F_i(p_i)=0$, uniformly bounded gradients, and
\begin{equation}\label{eq:ev-distortion}
 \sup_{x,y\in B_{R_i}(p_i)}
 \left||F_i(x)-F_i(y)|-d_i(x,y)\right|=o(R_i).
\end{equation}
Here the construction is performed initially on larger balls
to ensure the interior gradient bounds.

Define
\[
 E_i=
 \sum_{j,k=1}^m
 |\langle\nabla F_i^j,\nabla F_i^k\rangle-\delta_{jk}|^2
 +R_i^2\sum_{j=1}^m|\nabla^2F_i^j|^2.
\]
The splitting estimates give
\[
 \frac1{\mu_i(B_{2R_i}(p_i))}
 \int_{B_{2R_i}(p_i)}E_i\,d\mu_i\longrightarrow0.
\]
Choose $\varepsilon_i\downarrow0$ such that the preceding
average is at most $\varepsilon_i^2$, and set
\[
 D_i=\left\{y\in B_{R_i}(p_i):
 \sup_{0<r\leq R_i}
 \frac1{\mu_i(B_r(y))}
 \int_{B_r(y)}E_i\,d\mu_i\leq\varepsilon_i\right\}.
\]
By the weak $(1,1)$ maximal inequality and Bishop--Gromov
comparison,
\begin{equation}\label{eq:ev-density-good}
 \mu_i(B_{R_i}(p_i)\setminus D_i)
 \leq C(n)\varepsilon_i\mu_i(B_{R_i}(p_i)).
\end{equation}
In particular, \eqref{eq:ev-density-assumption} implies
\begin{equation}\label{eq:ev-good-volume}
 \frac{\mu_i(D_i)}{R_i^m}\longrightarrow\theta|B_{m}|.
\end{equation}

Choose arbitrary points $y_i\in D_i$ and scales
$0<s_i=o(R_i)$.
For each fixed $L>0$, eventually $Ls_i\leq R_i$.
The definition of $D_i$ therefore gives
\[
 \frac1{\mu_i(B_{Ls_i}(y_i))}
 \int_{B_{Ls_i}(y_i)}
 \sum_{j,k=1}^m
 |\langle\nabla F_i^j,\nabla F_i^k\rangle-\delta_{jk}|^2
 \,d\mu_i\leq\varepsilon_i
\]
and
\[
 \frac{s_i^2}{\mu_i(B_{Ls_i}(y_i))}
 \int_{B_{Ls_i}(y_i)}
 \sum_{j=1}^m|\nabla^2F_i^j|^2\,d\mu_i
 \leq\frac{s_i^2}{R_i^2}\varepsilon_i.
\]
The product lemma of Kapovitch--Wilking
\cite[Lemma~2.1]{KW11} gives, after passing to a subsequence,
\begin{equation}\label{eq:ev-density-split}
 \left(M_i,s_i^{-1}d_i,y_i,
       \frac{F_i-F_i(y_i)}{s_i}\right)
 \longrightarrow
 \left(\mathbb R^m\times Y,(0,y),
       \operatorname{pr}_{\mathbb R^m}\right).
\end{equation}
The maps converge locally uniformly to the Euclidean projection.

We claim that if $s_i\to\infty$, then $Y$ is a point.
Indeed, in the rescaled metric $\widetilde g_i=s_i^{-2}g_i$,
\[
 \operatorname{Ric}_{\widetilde g_i}\geq0,\qquad
 \operatorname{Scal}_{\widetilde g_i}\geq2s_i^2.
\]
Since $m+1=n-1$, the intermediate curvature
$\mathcal C_{m+1}$ in the notation of \cite{Ant26} satisfies
\[
 \mathcal C_{m+1,\widetilde g_i}
 =\frac12\operatorname{Scal}_{\widetilde g_i}
 \geq s_i^2.
\]
For every fixed $b>0$, the diameter estimate
\cite[Remark~4.2, equation~(13)]{Ant26} therefore gives
\[
 \operatorname{diam}Y\leq\frac{C(n,m)}b.
\]
Letting $b\to\infty$ proves the claim.

For $z\in\mathbb R^m$, define
\[
 A_i(z)=D_i\cap F_i^{-1}(B_1(z)).
\]
We claim that there exists $L>1$ independent of $i$ and $z$
such that
\begin{equation}\label{eq:ev-fiber-diameter}
 \operatorname{diam}A_i(z)\leq L.
\end{equation}
Otherwise, after passing to a subsequence, there would exist
$z_i\in\mathbb R^m$ and $y_i,y_i'\in A_i(z_i)$ such that
\[
 s_i=d_i(y_i,y_i')\longrightarrow\infty.
\]
Since $|F_i(y_i)-F_i(y_i')|\leq2$, the distortion estimate
\eqref{eq:ev-distortion} gives $s_i=o(R_i)$.

Applying \eqref{eq:ev-density-split} at scale $s_i$, the
preceding claim shows that the limit is $\mathbb R^m$.
However,
\[
 \frac{d_i(y_i,y_i')}{s_i}=1,\qquad
 \frac{|F_i(y_i)-F_i(y_i')|}{s_i}\longrightarrow0.
\]
The limiting points have distance one and the same Euclidean
coordinates, a contradiction. This proves
\eqref{eq:ev-fiber-diameter}.

By Fubini's theorem,
\begin{align*}
 \int_{\mathbb R^m}\mu_i(A_i(z))\,dz
 &=\int_{D_i}\int_{\mathbb R^m}
   \mathbf 1_{\{|F_i(y)-z|<1\}}\,dz\,d\mu_i(y)\\
 &=|B_{m}|\mu_i(D_i).
\end{align*}
By \eqref{eq:ev-distortion},
$F_i(D_i)\subset B_{R_i+o(R_i)}(0)$. Consequently,
\[
 |B_{m}|\mu_i(D_i)
 \leq|B_{m}|(R_i+o(R_i)+1)^m
       \sup_{z\in\mathbb R^m}\mu_i(A_i(z)).
\]
Using \eqref{eq:ev-good-volume}, we may choose
$z_i\in\mathbb R^m$ such that
\begin{equation}\label{eq:ev-fiber-lower}
 \mu_i(A_i(z_i))\geq\theta|B_{m}|-o(1).
\end{equation}

Choose $y_i\in A_i(z_i)$. By \eqref{eq:ev-fiber-diameter},
$A_i(z_i)\subset B_{2L}(y_i)$. Hence Bishop--Gromov comparison
gives
\[
 \mu_i(B_1(y_i))
 \geq(2L)^{-n}\mu_i(A_i(z_i))\geq c>0
\]
for all sufficiently large $i$.

We may now apply \eqref{eq:ev-density-split} at the original
scale $s_i=1$. We obtain a noncollapsed limit
\[
 (M_i,d_i,y_i,F_i-F_i(y_i))
 \longrightarrow
 (\mathbb R^m\times Z,(0,z),
  \operatorname{pr}_{\mathbb R^m}).
\]
Lemma~\ref{lem:ev-density-surface} implies
$\mathcal H^2(Z)\leq4\pi$.

After passing to a further subsequence, we may assume that
$z_i-F_i(y_i)\to z_*$ for some $|z_*|\leq1$.
By convergence of the maps and the uniform diameter bound,
every limit point of $A_i(z_i)$ belongs to
$\overline B_1(z_*)\times Z$.
Noncollapsed volume convergence and the closed-set upper bound
for weak convergence therefore give
\begin{align*}
 \limsup_{i\to\infty}\mu_i(A_i(z_i))
 &\leq\mathcal H^n(\overline B_1(z_*)\times Z)\\
 &=|B_{m}|\mathcal H^2(Z)
 \leq4\pi|B_{m}|.
\end{align*}
Combining this with \eqref{eq:ev-fiber-lower}, we conclude that
\[
 \theta|B_{m}|\leq4\pi|B_{m}|.
\]
Thus $\theta\leq4\pi$, as desired.
\end{proof}

We are now ready to determine the optimal coefficient in
Gromov's volume growth estimate.

\begin{theorem}
    Let $(M^n,g)$ be a complete, connected, noncompact Riemannian
manifold without boundary, where $n\geq3$. Suppose that
\[
 \operatorname{Ric}_g\geq0,\qquad
 \operatorname{Scal}_g\geq\sigma>0.
\]
Then, for every $o\in M$,
\begin{equation}\label{eq:ev-sharp}
 \displaystyle
 \limsup_{R\to\infty}
 \frac{\operatorname{Vol}_g(B_R(o))}{R^{n-2}}
 \leq\frac{8\pi}{\sigma}|B_{n-2}|.
\end{equation}
The coefficient is optimal and is attained by the round
product
\[
 S^2\left(\sqrt{\frac2\sigma}\right)
 \times\mathbb R^{n-2}.
\]
\end{theorem}

\begin{proof}
We first assume that $\sigma=2$.
If $\Lambda=-\infty$, the conclusion follows immediately
from \eqref{eq:sharp-reduction}. Suppose that
$\Lambda>-\infty$.
By Proposition~\ref{prop:ev-max}, there exist points
$y_j\in M$ and scales $L_j\to\infty$ such that
\[
 (M,L_j^{-1}d,L_j^{-m}\mu,y_j)
 \longrightarrow
 (\mathbb R^m,|\cdot|,e^\Lambda\mathcal L^m,0).
\]
Applying Proposition~\ref{prop:ev-density} to this sequence
gives
\[
 e^\Lambda\leq4\pi.
\]
In particular, we have established the sharp entropy bound
\begin{equation}\label{eq:ev-entropysharp}
\displaystyle
 \limsup_{t\to\infty}\sup_{x\in M}\omega_t(x)
 \leq\log(4\pi).
\end{equation}

Returning to the fixed center $o$ and using
Theorem~\ref{thm:ev-fixed}, we obtain
\begin{align}
 \limsup_{R\to\infty}
 \frac{\mu(B_R(o))}{|B_{m}|R^m}
 &=\exp\left(\limsup_{t\to\infty}\omega_t(o)\right)
 \notag\\
 &\leq\exp\left(\limsup_{t\to\infty}
                   \sup_{x\in M}\omega_t(x)\right)
 \notag\\
 &=e^\Lambda\leq4\pi.
 \label{eq:ev-sharp-chain}
\end{align}
This proves the desired estimate when $\sigma=2$.

For general $\sigma>0$, set
\[
 c=\frac{\sigma}{2},\qquad \widetilde g=cg.
\]
Then
\[
 \operatorname{Ric}_{\widetilde g}\geq0,\qquad
 \operatorname{Scal}_{\widetilde g}
 =c^{-1}\operatorname{Scal}_g\geq2.
\]
Since distances and volumes scale by $\sqrt c$ and $c^{n/2}$,
respectively, and $n-m=2$, we have
\begin{align}\label{scaling}
 \frac{\operatorname{Vol}_{\widetilde g}
 (B_{\sqrt cR}^{\widetilde g}(o))}
 {|B_{m}|(\sqrt cR)^m}
 =c^{(n-m)/2}
 \frac{\operatorname{Vol}_g(B_R^g(o))}{|B_{m}|R^m}=c\frac{\operatorname{Vol}_g(B_R^g(o))}{|B_{m}|R^m}.
\end{align}
Applying the normalized estimate gives
\[
 \limsup_{R\to\infty}
 \frac{\operatorname{Vol}_g(B_R(o))}{|B_{m}|R^m}
 \leq\frac{4\pi}{c}
 =\frac{8\pi}{\sigma}.
\]
This proves \eqref{eq:ev-sharp}.

Let $a=\sqrt{2/\sigma}$ and consider the product manifold
\[
 M=S^2(a)\times\mathbb R^m.
\]
Its Ricci curvature is nonnegative and
$\operatorname{Scal}_g=2/a^2=\sigma$.
For $o=(q,0)$ and $R>\pi a$, the product distance formula
gives
\[
 \operatorname{Vol}_g(B_R(o))
 =|B_{m}|\int_{S^2(a)}
 \left(R^2-d_{S^2(a)}(q,z)^2\right)^{m/2}\,dA(z).
\]
Dividing by $|B_{m}|R^m$ and applying dominated convergence,
we obtain
\begin{align*}
 \lim_{R\to\infty}
 \frac{\operatorname{Vol}_g(B_R(o))}{|B_{m}|R^m}
 &=\lim_{R\to\infty}\int_{S^2(a)}
 \left(1-\frac{d_{S^2(a)}(q,z)^2}{R^2}\right)^{m/2}\,dA(z)\\
 &=\operatorname{Area}(S^2(a))
 =4\pi a^2
 =\frac{8\pi}{\sigma}.
\end{align*}
Hence the coefficient in \eqref{eq:ev-sharp} is optimal.
\end{proof}

\section{Rigidity for $n=4$}
We now characterize equality in the sharp volume growth bound in
dimension four. Along a sequence of radii realizing equality, we use
entropy dissipation to show that the rescaled manifolds converge to
the Euclidean plane with the original base point fixed. The main
step is to recover an isometric splitting of $M$ from this planar
limit. The volume coefficient then determines the area of the
surface factor, and Gauss--Bonnet shows that it is a round sphere.

We claim a proposition here, which will be proved in next section.
\begin{prop}\label{prop:four-splitting}
Let $(M^4,g)$ be complete, connected, noncompact and without
boundary, with ${\rm Ric}_g\ge0$ and ${\rm Scal}_g\ge2$.
Suppose that for some $o\in M$ and $R_i\to\infty$,
\[
 (M,R_i^{-1}d_g,o)\longrightarrow(\mathbb R^2,|\cdot|,0)
\]
in the pointed Gromov--Hausdorff sense.
Then $M$ splits isometrically as $\mathbb R^2\times N^2$
with $N$ compact.
\end{prop}

\subsection{Proof of rigidity when $n=4$}
\begin{theorem}\label{thm:four-rigidity}
Let $(M^4,g)$ be complete, connected, noncompact and without
boundary, with ${\rm Ric}_g\geq0$ and ${\rm Scal}_g\geq\sigma>0$.
For $o\in M$, equality in \eqref{eq:ev-sharp}, namely
\[
 \limsup_{R\to\infty}\frac{\operatorname{Vol}_g(B_R(o))}{\pi R^2}
 =\frac{8\pi}{\sigma},
\]
holds if and only if $M$ is isometric to
$\mathbb R^2\times S^2(\sqrt{2/\sigma})$.
\end{theorem}

\begin{proof}
Rescale so that $\sigma=2$. Assume equality and choose $R_i\to\infty$
along which the volume ratio tends to $4\pi$. By \eqref{eq:ev-difference} and
\eqref{eq:ev-entropysharp},
\[
 \omega_{R_i^2}(o)\to\Lambda=\log(4\pi).
\]
By Proposition~\ref{prop:ev-max}, after passing to a subsequence,
\[
 (M,R_i^{-1}d,R_i^{-2}\mu,o)\longrightarrow(Y,d_Y,\nu,p)
\]
in the pointed measured Gromov--Hausdorff sense, with
\[
 \omega_t^Y(q)=\Lambda\qquad(q\in Y,\ 0<t<1).
\]
The centers in \eqref{eq:ev-euclidean-limit} may vary.
To identify $Y$ at the original scales, we recover the
heat kernel at every pole of $Y$.

Fix $q\in Y$ and take $q_i\to q$. Put $S_i=R_i^2$, $T=S_it$,
$s=T^{1/8}$ and $u_T=H_T(q_i,\cdot)$. As in the proof
of \eqref{eq:ev-diss}, write
\[
 \begin{aligned}
 j(T)&=\int_M u_T J_s\,d\mu,&
 L_T&=T\nabla^2\log u_T+\tfrac12K_s,\\
 W(T)&=\omega_T(q_i)+TI(T)-1,&
 B(T)&=P_T\omega_s(q_i).
 \end{aligned}
\]
Here $I(T)$ denotes the Fisher information of $u_T$ and
$F(s)=\sup_M\omega_s$.
The tail in \eqref{eq:ev-diss} is only known to vanish for a
fixed pole. We derive the required local estimate directly.
Heat kernel convergence
\cite[Theorem~3.3]{AHT18} gives
\[
 w_i(t)=\omega_{S_it}(q_i)\to\Lambda
\]
locally uniformly on $(0,1)$. Indeed, doubling bounds the rescaled unit
masses at $q_i$ above and below, and the Gaussian bounds
control the tails of the first two logarithmic moments.
By \eqref{eq:hk-propagate},
\[
 \omega_{T+s}(q_i)-Cs^{-1/3}
 \leq B(T)=P_T\omega_s(q_i)\leq F(s).
\]
Both bounds tend locally uniformly to $\Lambda$, since
$(T+s)/S_i=t+o(1)$ and $F(s)\to\Lambda$ by the monotonicity of $F(s)+Cs^{-1/3}$.
Also
\[
 W(S_it)=w_i+tw_i'\to\Lambda
\]
in $\mathcal D'(0,1)$.

The differential inequality used to prove \eqref{eq:ev-diss}
holds uniformly in the pole. With $c_0=1-\log2-1/8>0$,
\[
 2\int_Mu_T|L_T|^2\,d\mu+c_0|2-j(T)|
 \leq-t\partial_t\{W(S_it)-2B(S_it)\}+\mathcal E(S_it).
\]
For $I=[l,h]\subset(0,1)$ test against $\chi(t)/t$, where
$0\leq\chi\in C_c^\infty(0,1)$ equals one on $I$.
Integration by parts gives
\[
 \int_0^1\chi'(t)(W(S_it)-2B(S_it))\,dt
 \longrightarrow-\Lambda\int_0^1\chi'(t)\,dt=0.
\]
By \eqref{eq:ev-dyadic}, the error on each dyadic interval
$[A,2A]$ in $T$, integrated against $dT/T$, is at most
$C(A^{-1/24}+A^{-7/16})$. Thus
\begin{equation}\label{eq:four-local}
 \int_I\left(\int_Mu_T|L_T|^2\,d\mu+|2-j(T)|\right)
 \frac{dt}{t}\longrightarrow0.
\end{equation}

We claim that the moving poles satisfy the analogue of \eqref{eq:ev-test},
\[
 \int_I\sup_{\tau\in I}\left|\int_Mu_{S_i\tau}
 (S_it\Delta\log u_{S_it}+1)\,d\mu\right|dt\to0.
\]
Indeed,
\[
 T\Delta\log u_T+1={\rm tr} L_T+\tfrac12(2-J_s)
                  +\tfrac12(J_s-{\rm tr} K_s).
\]
The last term tested against $u_{S_i\tau}$ is uniformly
small for $\tau\in I$ by \eqref{eq:ev-kstrace}.
The first two tend to zero in integrated $L^1(u_T\,d\mu)$
by \eqref{eq:four-local} and
$\int u_T|2-J_s|\leq|2-j(T)|+Cs^{-1/3}$.
On $B_{D\sqrt{S_i}}(q_i)$ we have
$u_{S_i\tau}\leq C_{D,I}u_T$. Outside this ball the first two terms have
absolute values bounded by
$C_I(1+d(q_i,\cdot)/\sqrt{S_i})^3$ by
Lemma~\ref{heat estimate} and $|K_s|\leq C$.
The Gaussian tails vanish uniformly as $D\to\infty$.

We can now apply the mixed-moment calculation of
Proposition~\ref{prop:ev-radial} on $(0,1)^2$.
For $v_t=H_t^Y(q,\cdot)$ and $b_t=-\log v_t-\log(4\pi t)$,
the diagonal moment is $\Lambda+1$ by \eqref{eq:ev-flat-entropy}.
Hence \eqref{eq:ev-cross} gives
\[
 \int_Yv_\tau b_t\,d\nu=\Lambda+\tau/t.
\]
More explicitly, set $v_t^i=S_i u_{S_it}$, $b_t^i=-\log v_t^i-\log(4\pi t)$,
$\mu_i=S_i^{-1}\mu$ and $B_i(t,\tau)=\int_Mv_\tau^i b_t^i\,d\mu_i$.
The trace estimate gives
\[
 \int_I\sup_{\tau\in I}|\partial_\tau B_i(t,\tau)-1/t|\,dt\to0.
\]
It controls the diagonal as well as the mixed moment.
Expanding the square as in Proposition~\ref{prop:ev-radial} gives
\[
 \int_M v_\tau^i|t\nabla_i b_t^i-\tau\nabla_i b_\tau^i|^2\,d\mu_i
 \longrightarrow\tau+\tau-2\tau=0
\]
in distributions on $(0,1)^2$, where $\nabla_i$ is taken in $R_i^{-2}g$.
By nonnegativity, \eqref{eq:ev-variance} and convergence of
second moments, $tb_t-\tau b_\tau$ has zero variance under
$v_\tau\nu$. Continuity and positivity give
\[
 tb_t(y)-\tau b_\tau(y)=(t-\tau)\Lambda
\]
everywhere.
By the two-sided Gaussian estimates \cite[Theorem~1.1]{JLZ16},
$\tau b_\tau(y)\to d_Y(q,y)^2/4$ as $\tau\downarrow0$.
Since $q$ was arbitrary, we obtain
\begin{equation}\label{eq:four-kernel}
 H_t^Y(x,y)=\frac{e^{-\Lambda}}{4\pi t}
 \exp\left(-\frac{d_Y(x,y)^2}{4t}\right),\qquad 0<t<1.
\end{equation}

For $0<2a<t$, the semigroup identity gives
\[
 H_{t}^Y(x,y)=\langle H_{a}^Y(x,\cdot),P_{t-2a}^YH_{a}^Y(y,\cdot)
 \rangle_{L^2(\nu)}.
\]
Since $\|H_{a}^Y(x,\cdot)\|_2^2=H_{2a}^Y(x,x)<\infty$,
the spectral theorem gives analyticity in $t>0$, extending
\eqref{eq:four-kernel} to all positive times.
With respect to $e^{-\Lambda}\nu$, the same symmetric heat semigroup
has kernel $e^\Lambda H_{t}^Y$, exactly the Euclidean heat kernel in
dimension two. Its Dirichlet form is the original form multiplied
by $e^{-\Lambda}$.
Since $Y$ is complete and the measure is Radon with full
support, the theorem of Carron and Tewodrose \cite{CT22} gives
\[
 (Y,d_Y,\nu)\cong(\mathbb R^2,|\cdot|,4\pi\mathcal L^2).
\]

Proposition~\ref{prop:four-splitting} now gives
$M=\mathbb R^2\times N^2$ with $K_N={\rm Scal}_M/2\geq1$.
For $o=(0,q)$ and $R>\operatorname{diam}N$, slicing gives
\[
 \frac{\operatorname{Vol}(B_R(o))}{\pi R^2}
 =\int_N(1-d_N(q,z)^2/R^2)\,dA_N(z)
 \longrightarrow\operatorname{Area}(N).
\]
Thus
\[
 4\pi=\operatorname{Area}(N)\leq\int_NK_N\,dA_N
=2\pi\chi(N)\leq4\pi.
\]
Hence $\chi(N)=2$ and $K_N\equiv1$,
so $N$ is the unit round sphere. Undoing the normalization
$\widetilde g=(\sigma/2)g$ gives the stated radius.
The same slicing formula proves the converse.
\end{proof}

\subsection{proof of Proposition~\ref{prop:four-splitting}}
We prove Proposition~\ref{prop:four-splitting} by contradiction.
Suppose $M$ does not split off $\mathbb R^2$.
From now on $F$ denotes a harmonic map. Write $g_0$ for
the original metric and set
\[
 g_i=R_i^{-2}g_0,\qquad d=d_{g_i},\qquad
 \mu=\frac{dV_{g_0}}{\operatorname{Vol}_{g_0}(B_{R_i}^{g_0}(o))},
 \qquad V_s(x)=\mu(B_s(x)).
\]
Unmarked balls are centered at $o$, and ${\rm Av}_B$ denotes the $\mu$-average.
We use doubling and the following estimates on concentric balls,
\[
 {\rm Av}_{B_s}|f-{\rm Av}_{B_s}f|^2\le Cs^2{\rm Av}_{B_{2s}}|\nabla f|^2,
 \qquad \sup_{B_s}w\le C{\rm Av}_{B_{2s}}w
\]
for $w\ge0$ subharmonic.
By \cite[Proposition~2.2 and Remark~2.3]{Ant26}, applied on larger
balls, there are harmonic pairs $F=F_i:B_{10}\to\mathbb R^2$ with
$F(o)=0$ converging to the identity of the limit plane. On $B_6$
they are uniformly Lipschitz with distortion $o(1)$ and their images
are $o(1)$-dense in $B_5(0)$. For any pair $u$ put
\[
 G_u^{ab}=\langle\nabla u^a,\nabla u^b\rangle,\qquad
 {\rm Hess}f_u=\nabla^2u,\qquad
 \mathcal{R}_u=\sum_a{\rm Ric}(\nabla u^a,\nabla u^a).
\]
The splitting estimates give
\begin{equation}\label{fraw}
 \mathcal I_i=\int_{B_5}W\,d\mu\to0,\qquad
 W=|G_F-I|^2+|{\rm Hess}f_F|^2+\mathcal{R}_F .
\end{equation}
For the last term test $\Delta{\rm tr} G_F=2(|{\rm Hess}f_F|^2+\mathcal{R}_F)$
against a cutoff supported in $B_6$ and equal to one on $B_5$,
using $|\nabla G_F|\le C|{\rm Hess}f_F|$ and doubling.

On a Euclidean limit with harmonic
coordinates $v_i$ converging to the identity and $G_{v_i}\to I$
locally in mean square, any limiting measure $\nu$ satisfies
\[
 \int\partial_a\phi\,d\nu
 =\lim_i\int\sum_jG_{v_i}^{aj}(\partial_j\phi)(v_i)\,d\mu_i=0
 \qquad(\phi\in C_c^\infty(\mathbb R^2)).
\]
Indeed $\phi(v_i)$ vanishes near the boundary of a large fixed ball.
Thus $\nu$ is a multiple of Lebesgue measure, hence $\pi^{-1}dy$
when the unit ball has mass one. This applies to $(M,d,\mu,o)$
by doubling and harmonic approximation on expanding balls.

\begin{lemma}\label{lem:plane-test}
In the metrics $s^{-2}g_i$ with $sR_i\to\infty$, normalize
unit balls to have mass one. Suppose $v_i$ are uniformly
Lipschitz harmonic pairs on expanding balls, vanish at
the centers and satisfy, for every fixed $L$,
\[
 {\rm Av}_{B_L}(|G_{v_i}-I|^2+|{\rm Hess}f_{v_i}|^2)\to0.
\]
Then the limit is $(\mathbb R^2,|\cdot|,\pi^{-1}dy,0)$
and the maps converge to its standard coordinates.
\end{lemma}
\begin{proof}
By \cite[Lemma~2.1]{KW11} each subsequential limit splits
as $\mathbb R^2\times Z$ and the maps converge to the projection.
In dimension four the third intermediate curvature satisfies
\[
 \mathcal C_3=\tfrac12{\rm Scal}_{s^{-2}g_i}\ge(sR_i)^2\to\infty.
\]
For each fixed $a>0$ this lower bound is eventually at least
$a^2$. Thus \cite[Remark~4.2, (13)]{Ant26} gives
$\operatorname{diam}Z\le C/a$. Letting $a\to\infty$ makes $Z$
a point. The preceding argument identifies the limit measure.
\end{proof}

For $x\in B_4$, $0<s\le1/4$, set
\[
 \begin{gathered}
 A_{x,s}=({\rm Av}_{B_s(x)}G_F)^{-1/2},\qquad
 u=u_{x,s}=A_{x,s}(F-F(x)),\\
 d_0(x,s)={\rm Av}_{B_s(x)}
 \bigl(|G_u-I|^2+s^2(|{\rm Hess}f_u|^2+\mathcal{R}_u)\bigr).
 \end{gathered}
\]
A singular mean would force a nontrivial linear combination of the
components to be constant by unique continuation, contrary to image
density. An invertible affine change of $F$ changes the normalized pair only
by an orthogonal map. Scaling lengths and functions together preserves
$d_0$ as well.

\begin{lemma}
There are $L_i\to\infty$, $\delta_i\downarrow0$ and
$0<\epsilon_i=o(\delta_i^{10})$ such that, along a subsequence,
\begin{equation}\label{fbottom}
 L_i/R_i\to0,\qquad d_0(o,L_i/R_i)>\delta_i,\qquad
 \mathcal I_i\le\epsilon_i^2 .
\end{equation}
\end{lemma}
\begin{proof}
In the original metric define
\[
 a(L)=\inf_w {\rm Av}_{B_L^{g_0}(o)}
 \bigl(|G_w-I|^2+L^2(|{\rm Hess}f_w|^2+\mathcal{R}_w)\bigr)
\]
over harmonic pairs vanishing at $o$ with mean Gram matrix $I$.
If $a(L)=0$, the
energy bound and the mean value inequality for subharmonic squared
gradients give uniform interior gradient bounds on a minimizing
sequence. Integrating along radial geodesics bounds the functions.
Smooth interior compactness gives parallel orthonormal gradients
on the open ball. If this held for arbitrarily large $L$, a diagonal
limit would give a global pair $w$. Its gradient flows are complete
commuting isometries translating $w$ by the flow parameters. Each
orbit meets $w^{-1}(0)$ once, giving an isometry
\[
 \mathbb R^2\times w^{-1}(0)\to M,
\]
a contradiction.
Choose $L_i\to\infty$ with positive infima and $\delta_i\downarrow0$
strictly below them, then $\epsilon_i=o(\delta_i^{10})$ positive.
Now take successive terms in \eqref{fraw} with
$R_i>iL_i$ and $\mathcal I_i\le\epsilon_i^2$.
Scale invariance gives $d_0(o,L_i/R_i)\ge a(L_i)>\delta_i$.
\end{proof}

Apply the weak maximal inequality on the line to the pushforward
of $W\,d\mu|_{B_5}$ by $|F|$. Outside a set of length
$O(\mathcal I_i/\epsilon_i)$ we can choose $t\in[1,2]$ with
\begin{equation}\label{fwall}
 \int_{B_5\cap\{||F|-t|<l\}} W\,d\mu\le C\epsilon_i l
 \qquad(l>0).
\end{equation}
All target preimages are taken in $B_4$. By the distortion estimate,
the preimage of the closed disk of radius three stays away from $\partial B_4$.

\begin{lemma}
If $||F(x)|-t|\le Ls$, $x\in B_4$, $L_i/R_i\le s\le1/4$
and $L$ is fixed, then
\begin{equation}\label{fcircle}
 V_s(x)\asymp_L s^2,\quad
 |{\rm Av}_{B_s(x)}G_F-I|\le C_L\sqrt{\epsilon_i},\quad
 d_0(x,s)\le C_L\epsilon_i s^{3/4}.
\end{equation}
\end{lemma}
\begin{proof}
First prove $V_r(x)\ge cr^{9/4}$ by halving from a dyadic multiple
of $s$ in $[1/8,1/4]$ down to $s$. Measured convergence starts the
induction. While the bound holds down to $r$, write
$P_r={\rm Av}_{B_r(x)}G_F$. By Lipschitz control, \eqref{fwall} and
Poincar\'e,
\begin{align*}
 r^2{\rm Av}_{B_{2r}(x)}(|{\rm Hess}f_F|^2+\mathcal{R}_F)
 &\le C_L \frac{\epsilon_i r^3}{V_r(x)}
 \le C_L\epsilon_i r^{3/4},\\
 {\rm Av}_{B_r(x)}|G_F-P_r|^2&\le C_L\epsilon_i r^{3/4}.
\end{align*}
Successive means thus differ by at most $C_L\sqrt{\epsilon_i}r^{3/8}$
by doubling. The differences are summable, so \eqref{fraw} at
the largest scale gives $|P_r-I|\le C_L\sqrt{\epsilon_i}$.
Since $A_{x,r}=P_r^{-1/2}$, normalization gives
\[
 d_0(x,r)\le C_L\epsilon_i r^{3/4}.
\]
A first failure at $r/2$ implies
$V_{r/2}/V_r<2^{-9/4}$. Yet this ratio tends to $1/4$ at macroscopic
scales, and also if $r\to0$, since the estimates at $r$ and all larger
dyadic scales give the hypotheses of Lemma~\ref{lem:plane-test} for $(F-F(x))/r$
in units $r$. Here $rR_i\ge L_i\to\infty$ is essential.
This proves the preliminary bound. Doubling extends it
to intervening radii, where the same estimates and criterion apply.

For smooth $\psi\ge0$ supported in the unit disk and positive near
zero, put
\[
 M(r)=r^{-2}\int_{B_4}\psi((F-F(x))/r)\,d\mu.
\]
Take $0<r_0<\min\{1/12,1/(L+4)\}$. For $s\le r\le r_0$ the support
lies in $B_{3r}(x)$. Indeed a point at distance $d'\ge3r$ with
image distance at most $r$ contradicts macroscopic distortion if
$d'$ stays positive, and plane convergence at scale $d'$ otherwise.
Thus $M(r)\asymp V_r/r^2$ by Lipschitz control and doubling.
For $Y(y)=(y-F(x))\psi((y-F(x))/r)$, harmonicity gives
\[
 \int G_F:D(P_{3r}^{-1}Y)(F)\,d\mu=0.
\]
As $P_{3r}:D(P_{3r}^{-1}Y)=\operatorname{div}Y$,
differentiating in $r$ and subtracting this identity gives
\[
 |rM'(r)|=r^{-2}\left|\int\operatorname{div}Y(F)\,d\mu\right|
 \le Cr^{-2}\int_{B_{3r}(x)}|G_F-P_{3r}|\,d\mu
 \le C_L\sqrt{\epsilon_i}r^{3/8}M(r).
\]
Integrating the logarithmic derivative from $s$ to $r_0$ gives
$M(s)\asymp M(r_0)\asymp_L1$. Larger scales follow by convergence.
\end{proof}

Put $\Omega=B_4\cap\{|F|<t\}$. Let $r_*$ be the largest radius
$2^jL_i/R_i\le1/4$, $j\ge0$, with $d_0(x,r_*)>\delta_i$ somewhere
in $\Omega$. By \eqref{fbottom} it exists, $r_*R_i\to\infty$,
and $r_*\to0$ since \eqref{fraw} gives $d_0=O(\epsilon_i^2)$
at radii bounded below.

\begin{lemma}\label{lem:four-charts}
For $x\in\Omega$ and $r_*\le s\le1/8$, $d_0(x,s)=o(1)$ uniformly.
If $s\to0$, then
\begin{equation}\label{fplane}
 (M,s^{-1}d,V_s(x)^{-1}\mu,x,u_{x,s}/s)
 \to(\mathbb R^2,|\cdot|,\pi^{-1}dy,0,\mathrm{id}).
\end{equation}
For $s\le r\le1/8$ and $T=A_{x,r}A_{x,s}^{-1}$,
\begin{equation}\label{fratios}
 c(r/s)^{2-1/8}\le V_r/V_s\le C(r/s)^{2+1/8},\qquad
 \|T\|+\|T^{-1}\|\le C(r/s)^{1/8}.
\end{equation}
For fixed $L$, $\{|u_{x,s}|\le Ls\}\subset B_{C_Ls}(x)$ as $s\to0$.
\end{lemma}
\begin{proof}
For radii bounded below use \eqref{fraw}. For small $s$ restrict from a grid radius $r\in[2s,4s]$, where
$d_0\le\delta_i$. Doubling gives mean Gram $I+O(\sqrt{\delta_i})$
on the smaller ball in these coordinates. Renormalizing gives
\[
 \sup_{x\in\Omega}d_0(x,s)\le C\delta_i,
\]
including at $s=r_*$.
Restricting from a common enlarged ball likewise shows that changes
of normalization on nearby comparable balls approach orthogonal maps.
Indeed, $TT^T={\rm Av}_{B_s(x)}G_{u_{x,r}}$ for concentric balls.
Thus in units $s$ the mean squared errors vanish on every fixed ball. The mean of $|\nabla u|^2$ on $B_{8Ls}(x)$ tends to two,
so subharmonicity gives a Lipschitz bound on $B_{Ls}(x)$ independent
of fixed $L$. A diagonal choice and Lemma~\ref{lem:plane-test} give
\eqref{fplane}. The Gram matrices also converge in every finite mean
$L^p$ norm on these balls. Uniformly,
\[
 V_{2s}/V_s=4+o(1)
\]
and the singular values for a doubling are $1+o(1)$, also at fixed positive scales
by macroscopic convergence. For large $i$ the doubling ratios lie in $[2^{2-1/8},2^{2+1/8}]$
and the singular values in $[2^{-1/8},2^{1/8}]$. Multiplying
along dyadic chains and bounding the last factor by doubling gives
\eqref{fratios}. Finally, if $d'=d(x,y)$ satisfies $d'/s\to\infty$ and stays bounded below,
\eqref{fratios} at fixed radius gives $|u(y)|\ge cs^{1/8}$.
If instead $d'\to0$ and $d'/s\to\infty$, \eqref{fplane} at scale $d'$ and \eqref{fratios}
give
\[
 |u(y)|/s\ge c(d'/s)^{7/8}.
\]
Both exclude $|u(y)|\le Ls$.
\end{proof}

Let $\mathcal S=\{2^kr_*:k\ge0,\ 2^kr_*\le1/8\}$ with $k$ integral.
For $x\in\Omega$ and $s\in\mathcal S$ use $s^{-2}g_i$,
$\mu/V_s(x)$ and $v=u_{x,s}/s$. Write $G=G_v$,
$H={\rm Hess}f_v$, and $B_L=B_{Ls}^{g_i}(x)$ in these units.
Since a change of target coordinates adds a term quadratic
in $dv$ to the Hessian, define
\begin{equation}\label{fexcess}
 \begin{aligned}
 e(x,s)&=\min_C\left\{
 {\rm Av}_{B_1}\bigl(|H-C(dv,dv)|^2+\mathcal{R}_v\bigr)+|C|^4\right\},\\
 h(x,s)&=s^3\epsilon_i^2+\sup_{r\ge s}(s/r)^3e(x,r).
 \end{aligned}
\end{equation}
All radii in suprema and sums belong to $\mathcal S$.
The arrays $C^a_{jk}=C^a_{kj}$ are constant, with
$C(dv,dv)^a=C^a_{jk}dv^j\otimes dv^k$. We sum repeated indices.
Write $C_B$ for the minimizer, $B=B_s^{g_i}(x)$. It exists
and is unique by coercivity and strict convexity.
By the gradient bound and mean square convergence of $G$,
\[
 {\rm Av}_{B_1}|C(dv,dv)|^2=(1+o(1))|C|^2
\]
uniformly in $C$.
Comparison with zero gives
\begin{equation}\label{fcomp}
 e(x,s)\le d_0(x,s),\qquad |C_B|^2\le C'd_0(x,s).
\end{equation}
Put
\[
 Q^{ab}_j=\mathcal L(C)^{ab}_j=C^a_{jb}+C^b_{ja}.
\]
This map is invertible since $2C^a_{jk}=Q^{ak}_j+Q^{aj}_k-Q^{jk}_a$.

\begin{lemma}\label{faff}
Let $s\to0$, $h=h(x,s)$, $C=C_B$, and let $P_*(v)=P_0+P_1v$
be the $L^2(B_1)$ projection of $G$ onto affine functions of $v$.
For each fixed $L\ge1$, uniformly in the balls,
\[
 \begin{gathered}
 |C|^2=o(\sqrt h),\qquad \sum_j C^a_{jj}=O(\sqrt h),\\
 P_0-I=O(|C|+\sqrt h),\qquad P_1=\mathcal L(C)+O(\sqrt h),\\
 \|G-P_*(v)\|_{2,L}=o_L(\sqrt h),
 \qquad \|f\|_{2,L}=({\rm Av}_{B_L}|f|^2)^{1/2}.
 \end{gathered}
\]
\end{lemma}
\begin{proof}
For fixed dyadic $L$, take $T=A_{x,Ls}A_{x,s}^{-1}$.
For large $i$ we have $Ls\in\mathcal S$. The coordinates at scale $Ls$ are $Tv/L$, so the corresponding
minimizer in our units is
\[
 C'_L=L^{-1}T^{-1}C_{B_{Ls}^{g_i}(x)}(T,T).
\]
The Hessian norm gains a factor $L$ in passing to the
larger ball's units. The coefficient penalty transforms with
the fourth power of this factor. Since $T$ approaches the
orthogonal group and $e(x,Ls)\le L^3h$, we obtain
\begin{equation}\label{flinear}
 |C'_L|\le(1+o(1))L^{-1/4}h^{1/4},\quad
 \|H-C'_L(dv,dv)\|_{2,L}\le(1+o(1))L^{1/2}\sqrt h.
\end{equation}
Restriction to $B_1$ gives $|C'_L-C|=O_L(\sqrt h)$.
Here the constants in the restriction may depend on $L$.
Since $h\to0$ uniformly by \eqref{fcomp}, for each fixed dyadic $L$,
\[
 \limsup_{i\to\infty}|C|/h^{1/4}\le L^{-1/4}.
\]
Letting $L\to\infty$ yields $|C|^2=o(\sqrt h)$.
The same holds for $C'_L$ for fixed $L$.
Taking the trace of the residual on $B_1$ and using harmonicity
and ${\rm Av}_{B_1}G=I$ gives the trace estimate.

On every fixed ball $\|H-C(dv,dv)\|_{2,L}=O_L(\sqrt h)$
and ${\rm Av}_{B_L}\mathcal{R}_v=O_L(h)$ by restriction from larger dyadic balls.
From
\[
 dG^{ab}=H^a(\nabla v^b,\cdot)+H^b(\nabla v^a,\cdot)
\]
and Poincar\'e we get $\|G-I\|_{2,L}=O_L(|C|+\sqrt h)$.
Replacing $G$ by $I$ in its contraction with $C$ therefore costs
$o_L(\sqrt h)$, giving
\[
 \|\nabla(G-\mathcal L(C)v)\|_{2,L}=O_L(\sqrt h).
\]
Polarized Bochner gives
\[
 \Delta G^{ab}/2=\langle H^a,H^b\rangle+
{\rm Ric}(\nabla v^a,\nabla v^b).
\]
Positivity of both matrices gives
\[
 {\rm Av}_{B_L}|\Delta G|\le C'{\rm Av}_{B_L}(|H|^2+\mathcal{R}_v)=o_L(\sqrt h).
\]
Set
\[
 Z=\frac{G-\mathcal L(C)v-{\rm Av}_{B_1}(G-\mathcal L(C)v)}{\sqrt h}.
\]
The gradient estimate and Poincar\'e give local $H^{1,2}$ bounds.
To see strong local $L^2$ compactness, take a maximal $r$-separated
net on a fixed ball and normalize $(2r-s^{-1}d(\cdot,x_j))_+$ to give
a partition of unity in the scaled metric. Approximate $Z$ by the
weighted averages of $Z$ on $B_{2r}(x_j)$. Poincar\'e and bounded
overlap bound the squared $L^2$ error by $Cr^2\int|\nabla Z|^2$
on a slightly larger ball. At fixed $r$ the number of centers and
the averages are bounded by doubling and the local $L^2$ bound.
After taking subsequences of centers and averages the approximants
converge uniformly. A diagonal argument as $r\downarrow0$ gives
strong local $L^2$ convergence.
Each limit $Z_\infty$ on the plane is harmonic. Indeed, for
$\phi\in C_c^\infty(\mathbb R^2)$, Lemma~\ref{lem:four-charts}
allows us to integrate on a fixed enlarged ball, where
\[
 \int Z\,G:D^2\phi(v)\frac{d\mu}{V_s(x)}
 =\int\phi(v)\Delta Z\frac{d\mu}{V_s(x)}\to0.
\]
Use $G\to I$ in local $L^2$ and \eqref{fplane} on the left.

Repeat the gradient estimate on $B_{2L}$ with $C'_{2L}$.
For fixed dyadic $L$, $|C'_{2L}|\|G-I\|_{2,2L}/\sqrt h\to0$.
Thus \eqref{flinear} gives, with $C'$ independent of $L$,
\[
 \limsup_{i\to\infty}
 \frac{\|\nabla(G-\mathcal L(C'_{2L})v)\|_{2,2L}}{\sqrt h}
 \le C'L^{1/2}.
\]
The change of slope $\mathcal L(C'_{2L}-C)/\sqrt h$ is bounded
for fixed $L$. Poincar\'e and passage to the limit give
\[
 \inf_{\ell\ {\rm affine}}
 \|Z_\infty-\ell\|_{2,L}\le C'L^{3/2}.
\]
Interior harmonic estimates yield
\[
 \sup_{B_{L/2}}|\nabla^2Z_\infty|\le C'L^{-1/2},
\]
so $Z_\infty$
is affine. The moment matrix of $(1,v^1,v^2)$ on $B_1$ has a
positive definite limit. Thus the affine projection of $Z$
converges to $Z_\infty$ on every fixed ball. Undoing the normalization
gives the asserted residual and slope, and averaging gives $P_0$.
The subsequence argument applies to every choice of balls.
\end{proof}

The radius $r_*$ detects a defect at one point. For the integral
estimates we choose a second radius $b$. Returning to $g_i$, set
\[
 E_s=\int_\Omega e(x,s)\frac{d\mu(x)}{V_s(x)},\qquad
 S=E_b=\max_{s\in\mathcal S}E_s.
\]
The integrands are measurable by taking the infimum over rational
arrays. We will not need a bound on $b/r_*$.

\begin{lemma}\label{lem:total-error}
We have $b\to0$, $bR_i\to\infty$ and
\begin{equation}\label{fsum}
 S\ge c\delta_i^2,\qquad
 \int_\Omega h(x,b)\frac{d\mu(x)}{V_b(x)}\le CS.
\end{equation}
For fixed $A>0$ the part of $E_b$ with $t-|F(x)|\le Ab$ is $o(S)$.
\end{lemma}
\begin{proof}
Choose $x$ with $d_0(x,r_*)>\delta_i$. By \eqref{fcircle},
$(t-|F(x)|)/r_*\to\infty$. For $y\in B_{r_*/2}(x)\subset\Omega$,
restrict the minimizer on $B_{4r_*}(y)$ to $B_{2r_*}(x)$.
By doubling and comparable normalizations, the mean squared residual
and Ricci term are at most $C e(y,4r_*)$. The squared coefficient
is at most $\sqrt{e(y,4r_*)}$ by the penalty. The gradient bound
therefore controls the mean squared Hessian by $C\sqrt{e(y,4r_*)}$
in units $r_*$. Poincar\'e on the Gram matrix gives
\[
 \delta_i<d_0(x,r_*)\le C\sqrt{e(y,4r_*)}.
\]
Since $4r_*\in\mathcal S$ for large $i$, integration and doubling yield
\[
 S\ge E_{4r_*}\ge c\delta_i^2
 \int_{B_{r_*/2}(x)}\frac{d\mu(y)}{V_{4r_*}(y)}
 \ge c'\delta_i^2.
\]
At scales bounded below $E_s=O(\epsilon_i^2)$ by \eqref{fraw}
and \eqref{fbottom}. Hence $b\to0$ and $bR_i\ge r_*R_i\to\infty$.

It remains to control the contribution of larger radii.
By \eqref{fratios}, $V_b\ge cb^{2+1/8}$ and
\[
 (b/r)^3V_r/V_b\le C(b/r)^{7/8}
\]
for $r\ge b$. Consequently
\[
 \int_\Omega h(x,b)\frac{d\mu(x)}{V_b(x)}
 \le Cb^{7/8}\epsilon_i^2+C\sum_{r\ge b}(b/r)^{7/8}E_r\le C'S.
\]
If $t-|F(x)|\le As$ in $\Omega$, Poincar\'e and \eqref{fcircle} give
\begin{equation}\label{eq:collar-energy}
 e(x,s)\le d_0(x,s)
 \le C_A\int_{B_{2s}(x)}(|{\rm Hess}f_F|^2+\mathcal{R}_F)\,d\mu .
\end{equation}
Since $\int_{B_{2s}(w)}V_s(x)^{-1}d\mu(x)\le C$ by doubling,
Fubini and \eqref{fwall} bound this part of $E_s$ by $C_A\epsilon_i s$,
which is $o(S)$ at $s=b$.
\end{proof}

On $D=B_t(0)\subset\mathbb R^2$ we fit an inverse metric $P=\gamma^{-1}$
to $G_F$ and a measure $\lambda\,dy=\rho\,dA_\gamma$ to the image
measure, so $\rho=\lambda\sqrt{\det P}$. Fix $x\in\Omega$ and write
\[
 A=A_{x,b},\quad V=V_b(x),\quad h=h(x,b),\quad
 z=z_x(y)=A(y-F(x))/b,\quad v=z_x\circ F .
\]
In $z$ coordinates divide both metrics by $b^2$ and use the measure
$\mu/V$. In these units, with $\nu=v_\#(\mu|_{B_4^{g_i}(o)}/V)$ and $G=G_v$,
\[
 \widehat P=APA^T,\qquad
 \widehat\lambda=\frac{b^2\lambda}{V|\det A|},\qquad
 \widehat\rho=\frac{b^2\rho}{V}
 =\widehat\lambda\sqrt{\det\widehat P}.
\]
Here $\|\cdot\|_2$ uses $\mu/V$ on the preimage of the indicated region.
By Lemma~\ref{lem:four-charts}, the preimage of any fixed disk $B_L(0)$
in these coordinates lies in $B_{C_Lb}(x)$.

\begin{lemma}\label{fmetric}
There are smooth $\gamma$ and $\rho>0$ on $D$ such that on
$B_L(0)\cap z_x(D)$, uniformly in $x$ for each fixed $L$,
\begin{align}
 &\widehat P=I+o_L(1),\quad c_L\le\widehat\rho\le C_L,\quad
 \|G-\widehat P(v)\|_2=o_L(\sqrt h),\label{fm1}\\
 &|\partial\widehat P|^2+
 \sum_{k=2}^4(|\partial^k\widehat P|+|\partial^k\widehat\rho|)
 =o_L(\sqrt h),\label{fm2}\\
 &|\partial\widehat\rho|=O_L(\sqrt h),\qquad
 \widehat\Gamma^a_{jk}\widehat P^{jk}
 =\widehat P^{aj}\partial_j\log\widehat\rho+o_L(\sqrt h),\label{fm3}\\
 &|\partial\widehat P|\le C_L(\sqrt{d_0(x,b)}+\sqrt h),\label{fm4}\\
 &\left|\int\phi\,d\nu-\int\phi\,\widehat\rho\,dA_{\widehat\gamma}\right|
 \le o_L(\sqrt h)\|\phi\|_{C^1}.\label{fm5}
\end{align}
Here $\widehat\Gamma$ is the Christoffel array of $\widehat\gamma$
and $\phi$ ranges over smooth functions compactly supported in this region.
\end{lemma}

\begin{proof}
First work on full $z$-disks, including near the boundary.
Write $P_*=P_0+P_1z$ for the affine fit in Lemma~\ref{faff} and
\[
 \xi^a=\partial_jP_*^{ja}.
\]
Harmonicity of $v^a$ gives
\[
 \left|\int P_*^{ja}\partial_j\phi\,d\nu\right|
 \le o_L(\sqrt h)\|\phi\|_{C^1},
\]
since replacing $P_*(v)$ by $G$ gives zero and the preimage of the
support stays away from $\partial B_4$. Test with $(P_*^{-1})_{ak}\phi$
and sum in $a$. Differentiating $P_*P_*^{-1}=I$ gives
\begin{align*}
 \int\partial_k\phi\,d\nu
 &=\int(P_*^{-1})_{ak}\xi^a\phi\,d\nu
    +o_L(\sqrt h)\|\phi\|_{C^1}\\
 &=\xi^k\int\phi\,d\nu+o_L(\sqrt h)\|\phi\|_{C^1},
\end{align*}
as $|\xi|^2+|\xi|\,|P_*-I|=o_L(\sqrt h)$. Testing with
$(1+\xi\cdot z)\phi$ shows that the gradient of
$\nu'=(1+\xi\cdot z)\nu$ is $o_L(\sqrt h)$ in the dual of $C^1$. Explicitly,
\[
 \left|\int\partial_k\phi\,d\nu'\right|
 \le o_L(\sqrt h)\|\phi\|_{C^1}.
\]

Fix a nonnegative smooth bump $\beta$ of integral one near zero and set
$c_x=\int\beta\,d\nu'\to1/\pi$ by \eqref{fplane}.
Write $f=\phi-\beta\int\phi\,dz$, $m(w)=\int f(u,w)\,du$.
For a fixed smooth compactly supported $\alpha$ of integral one, the field
\[
 \left(\int_{-\infty}^{z_1}[f(u,z_2)-\alpha(u)m(z_2)]\,du,\
 \alpha(z_1)\int_{-\infty}^{z_2}m(w)\,dw\right)
\]
has divergence $f$, support in a fixed larger square and $C^1$ norm
at most $C_L\|\phi\|_{C^1}$. Thus
\[
 \int f\,d\nu'=o_L(\sqrt h)\|\phi\|_{C^1}.
\]
Replacing $\phi$ by $\phi/(1+\xi\cdot z)$ and using
$|\xi|^2=o(\sqrt h)$, we obtain on full disks
\[
 \left|\int\phi\,d\nu-\int\phi\lambda_*\,dz\right|
 \le o_L(\sqrt h)\|\phi\|_{C^1},\qquad
 \lambda_*=c_x(1-\xi\cdot z).
\]
This estimate is uniform over the $C^1$ unit ball, as required
for the curvature tests below.

We next cover $D$ by ellipses $U_x(4)$, where $U_x(L)=\{|z_x|<L\}$.
If $\ell=t-|F(x)|$ satisfies $\ell/b\to\infty$, comparison at radius $\min(\ell,1/8)$
by \eqref{fratios} and \eqref{fcircle} (or by macroscopic
convergence if $\ell$ stays positive) gives
\[
 \|A^{-1}\|\le C(\ell/b)^{1/8}.
\]
Thus $U_x(L)$ has radius $o(\ell)$.
If $\ell=O(b)$ then $A=I+o(1)$. For $y$ in the relative closure of
the union choose $x$ with $|z_x(y)|\le5$ by boundedness of $A$ for fixed $i$.
By \eqref{fplane} find $x'\in B_{8b}(x)\cap\Omega$ with
\[
 |z_x(F(x'))-z_x(y)|\le1/4+o(1),
\]
first moving $y$ inward by $b/4$
if within $b/4$ of the circle. Indeed, if $\ell=O(b)$, the error
in the original target is $o(b)$ after this shift. If $\ell/b\to\infty$,
the full enlarged ellipse already lies in $D$. The coordinate changes at distance
$O(b)$ have singular values $1+o(1)$, hence $|z_{x'}(y)|<1$.
Thus the union meets $D$ in a relatively closed set.
This set is also nonempty and relatively open, proving coverage. Replacing $x'$ by a point $x_j$ within
$b$ of it from a maximal $b$-separated net in $\Omega$ still gives
coverage by $U_{x_j}(4)$, by \eqref{fplane}.

If $U_x(L)$ meets $U_{x_j}(8)$ then $d(x,x_j)\le C_Lb$.
Otherwise along a subsequence $r=d(x,x_j)$ satisfies $r/b\to\infty$
and $r\to0$ by macroscopic convergence
and the ellipse bounds. Comparing at scale $r$ via the intersection
and \eqref{fratios} gives
\[
 |A_{x,r}(F(x_j)-F(x))|\le C_L b(r/b)^{1/8}=o(r),
\]
contradicting \eqref{fplane}. Doubling bounds the overlap.
Normalizing fixed cutoffs in $z_{x_j}$ equal to one on $B_4(0)$
and supported in $B_8(0)$ gives a partition $\chi_j$ with uniformly
bounded derivatives through order four in each such chart.

Whenever $d(x,x_j)\le C_Lb$,
\begin{equation}\label{eq:h-overlap}
 h(x_j,b)\le C_L h(x,b).
\end{equation}
Indeed, for fixed dyadic $Q>C_L+2$, restricting the minimizer on
$B_{Qr}(x)$ to $B_r(x_j)$ for $r\ge b$ gives $e(x_j,r)\le C_Qe(x,Qr)$
by doubling and comparable normalizations. If $Qr>1/8$, use
$e(x_j,r)\le C_Q\epsilon_i^2$ by \eqref{fraw} and \eqref{fbottom}.
The weight $(b/r)^3$ absorbs this into $C_Qb^3\epsilon_i^2$.

For $z_{x_j}=Bz+c$, $V_j=V_b(x_j)$, the fits at $x_j$ in our units are
\[
 \widetilde P_j=B^{-1}P_j(Bz+c)B^{-T},\qquad
 \widetilde\lambda_j=\frac{V_j}{V}|\det B|\,\lambda_j(Bz+c).
\]
Here the mass ratio accounts for the change from $\mu/V_j$
to $\mu/V$, and $|\det B|$ is the Euclidean Jacobian.
By \eqref{eq:h-overlap}, the coefficients of these two fits differ
from those of $P_*,\lambda_*$ by $o_L(\sqrt h)$. Indeed, compare both matrix
fits with $G$ on $B_b(x)$ and use the invertible limiting moment matrix
of $(1,v)$. Compare both densities with $\nu$ using the tests
$\beta,\beta z_1,\beta z_2$ on full enlarged disks.
Average the positive fits in the original coordinates with weights
$\chi_j$ to get $P,\lambda$. In each chart,
\[
 \widehat P-P_*=\sum_j\chi_j(\widetilde P_j-P_*),\qquad
 \widehat\lambda-\lambda_*=\sum_j\chi_j(\widetilde\lambda_j-\lambda_*).
\]
Bounded overlap and the derivative bounds on the cutoffs give
\[
 \|\widehat P-P_*\|_{C^4}+
 \|\widehat\lambda-\lambda_*\|_{C^4}=o_L(\sqrt h).
\]
This proves \eqref{fm1}, \eqref{fm4} and \eqref{fm5} by
Lemma~\ref{faff} and \eqref{fcomp}. Indeed,
\[
 \partial\widehat P=P_1+o_L(\sqrt h)
 =\mathcal L(C_{B_b^{g_i}(x)})+O_L(\sqrt h).
\]
Products of first derivatives
are $o_L(\sqrt h)$, so the density formula gives \eqref{fm2}.

Using $\widehat\rho=\widehat\lambda\sqrt{\det\widehat P}$
in the coordinate formula for the Laplacian yields
\[
 \widehat\Gamma:\widehat P-\widehat P\,\partial\log\widehat\rho
 =-\operatorname{div}\widehat P-\widehat P\,\partial\log\widehat\lambda
 =-\xi+\xi+o_L(\sqrt h).
\]
Metric compatibility gives
\[
 \mathcal L(\widehat\Gamma)=-P_1+o_L(\sqrt h)
\]
since $|\partial\widehat P|\,|\widehat P-I|=o_L(\sqrt h)$.
Thus
\[
 \widehat\Gamma=-C_{B_b^{g_i}(x)}+O_L(\sqrt h),
\]
whose contraction with $\widehat P$ is $O_L(\sqrt h)$ by the trace estimate in
Lemma~\ref{faff}. This proves \eqref{fm3}.
\end{proof}

Regard $F$ as a map from $(\Omega,g_i)$ to $(D,\gamma)$. Suppressing
composition with $F$, set
\[
\begin{aligned}
 T&=\nabla dF=\nabla^2F+\Gamma(dF,dF),&
 \tau&={\rm tr}_{g_i}T=\Gamma:G_F,\\
 q&=\tfrac12{\rm tr}(\gamma G_F),& J&=\det(\gamma G_F),\\
 U&=\gamma_{ab}{\rm Ric}(\nabla F^a,\nabla F^b),&
 Z^\flat&=\langle\tau,dF\rangle_\gamma .
\end{aligned}
\]
Here $\Gamma$ denotes the Christoffel symbols of $\gamma$.
The components of $F$ are harmonic, though its tension $\tau$ may
be nonzero. The Bochner formula for maps gives
\[
 \Delta q=|T|^2+U-2K_\gamma J+\operatorname{div}Z-|\tau|^2 .
\]
Indeed, in dimension two the target curvature contraction is
\[
 K_\gamma(({\rm tr}(\gamma G_F))^2-{\rm tr}((\gamma G_F)^2))=2K_\gamma J,
\]
and
\[
 \langle\nabla\tau,dF\rangle_\gamma=\operatorname{div}Z-|\tau|^2.
\]
Take a radial cutoff $0\le\eta\le1$ equal to one on $|y|\le t-2b$
and zero on $|y|\ge t-b$, with $|\partial^k\eta|\le C_k b^{-k}$
for $k=1,2$. The weight $\eta/\rho$ has compactly supported pullback
in $\Omega$. Integrating by parts against this weight gives
\begin{equation}\label{fint}
\begin{aligned}
 \mathcal D&:=\int_\Omega\frac{\eta}{\rho}(|T|^2+U)\,d\mu\\
 &=2\int_\Omega\frac{\eta}{\rho}K_\gamma J\,d\mu
   +\int_\Omega(q-1)\Delta(\eta/\rho)\,d\mu\\
 &\quad+\int_\Omega\frac{\eta}{\rho}
   \langle\tau,\tau-dF(\nabla\log\rho)\rangle_\gamma\,d\mu
   +\int_\Omega\rho^{-1}\langle Z,\nabla\eta\rangle\,d\mu .
\end{aligned}
\end{equation}
Here gradients and Laplacians of pulled-back functions act on the
domain. The factor $\rho^{-1}$ removes the image density in the curvature
integral. Its derivative produces the second term of the tension
pairing, which will cancel the leading contribution of $\tau$.
We insert the partition $\chi_j(F)$ into each integral
only after taking all derivatives in \eqref{fint}.

Use the centers $x_j$ from Lemma~\ref{fmetric} and put $h_j=h(x_j,b)$.
Let $\mathcal B$ consist of indices with $t-|F(x_j)|\le A_0 b$.
By the ellipse bounds and the Lipschitz estimate choose $A_0$ large
enough that for $j\notin\mathcal B$, $\eta=1$ on $\operatorname{supp}\chi_j$
and $B_b(x_j)\subset\Omega$. For these indices
\[
 \sum_{j\notin\mathcal B} h_j\le CS
\]
by integrating \eqref{eq:h-overlap} against $d\mu(x)/V_b(x)$ on
the disjoint balls $B_{b/3}(x_j)$ and using doubling and \eqref{fsum}.

\begin{lemma}\label{lem:four-band}
For $j\in\mathcal B$ set
\[
 d_j=b^3\epsilon_i^2+\sum_{r\in\mathcal S,\ r\ge b}(b/r)^3d_0(x_j,r).
\]
Then $h_j\le d_j$ and
\[
 \#\mathcal B\le C/b,\qquad
 \sum_{j\in\mathcal B}d_j\le C\epsilon_i b,\qquad
 \sum_{j\in\mathcal B}\sqrt{d_j}\le C\sqrt{\epsilon_i}=o(S).
\]
\end{lemma}
\begin{proof}
By \eqref{fcircle}, $A_{x_j,b}=I+o(1)$ on the collar.
The images of the centers there are $b/2$-separated. Otherwise the
preimage bound of Lemma~\ref{lem:four-charts} places a violating pair
within $O(b)$ of each other, and \eqref{fplane} contradicts their
$b$-separation. Disjoint disks of radius $b/4$ around these images
lie in an annulus of width $O(b)$, giving the count.
For $r\ge b$ the balls $B_{2r}(x_j)$ have multiplicity at most $Cr/b$.
Indeed, at a common point $w$ the corresponding disks also lie within
$Cr$ of $F(w)$, cutting out area at most $Cbr$ in this annulus.
Thus \eqref{eq:collar-energy} and \eqref{fwall} give
\[
 \sum_{j\in\mathcal B}d_0(x_j,r)
 \le C\frac rb\int_{B_5\cap\{||F|-t|<Cr\}}
 (|\nabla^2F|^2+\mathcal{R}_F)\,d\mu\le C\epsilon_i r^2/b .
\]
Weighting and summing from $r=b$ yields
\[
 \sum_{j\in\mathcal B}d_j\le Cb^2\epsilon_i^2+
 C\epsilon_i b\sum_{r\ge b}b/r\le C'\epsilon_i b.
\]
Cauchy--Schwarz, \eqref{fbottom} and \eqref{fsum} give
\[
 \sum_{j\in\mathcal B}\sqrt{d_j}\le
 \left(\#\mathcal B\sum_{j\in\mathcal B}d_j\right)^{1/2}
 \le C\sqrt{\epsilon_i}=o(S).
\]
The inequality $h_j\le d_j$ follows from \eqref{fcomp}.
\end{proof}

\begin{lemma}\label{lem:four-covariant}
We have $0\le\mathcal D=o(S)$.
\end{lemma}
\begin{proof}
In each chart use the hatted units of Lemma~\ref{fmetric}.
The quantities $q,J$ are unchanged. The factor $b^{-2}$ for
each term with two derivatives cancels the factor $b^2$ in
$\rho^{-1}d\mu=b^2\widehat\rho^{-1}d\mu/V$. In particular,
\[
 \widehat K=b^2K_\gamma,\quad
 |\widehat T|^2=b^2|T|^2,\quad
 \widehat U=b^2U,\quad
 |\widehat\tau|^2=b^2|\tau|^2.
\]

\smallskip
\noindent\textit{Interior terms.}
For $j\notin\mathcal B$ put $h=h_j$. On this patch
Lemma~\ref{fmetric} and the gradient bound give
\[
 \|q-1\|_2+\|J-1\|_2=o(\sqrt h),\qquad
 \|\widehat K\|_{C^1}=o(\sqrt h),\qquad
 |\Delta(\widehat\rho^{-1}\circ v)|=O(\sqrt h).
\]
Indeed $\widehat\gamma G-I=o_{L^2}(\sqrt h)$ is bounded,
curvature involves second derivatives of the metric and products of
first derivatives, and $\Delta(f\circ v)=G:\partial^2 f(v)$.
Replacing $J$ by one costs $o(h)$. The test function
$\chi_j\eta\widehat K/\widehat\rho$ has $C^1$ norm $o(\sqrt h)$.
The uniform dual estimate of Lemma~\ref{fmetric} therefore replaces
the image measure by the fitted measure at a cost of $o(h)$.
The curvature and area scalings cancel, so in the original units,
\[
 \int_\Omega \chi_j(F)\frac{\eta}{\rho}K_\gamma J\,d\mu
 =\int_D\chi_j\eta K_\gamma\,dA_\gamma+o(h).
\]
The term with $q-1$ costs $o(h)$ by Cauchy--Schwarz.
For the tension term use \eqref{fm1} and \eqref{fm3} to obtain
\[
 \widehat\tau=\widehat\Gamma:G
 =\widehat P\,\partial\log\widehat\rho+o_{L^2}(\sqrt h)
 =dv(\nabla\log(\widehat\rho\circ v))+o_{L^2}(\sqrt h).
\]
Thus the two factors in the tension pairing have $L^2$ norms
$O(\sqrt h)$ and $o(\sqrt h)$, respectively. The last term vanishes.
Since $\sum_{j\notin\mathcal B}h_j\le CS$, the total interior error is $o(S)$.

\smallskip
\noindent\textit{Boundary terms.}
For $j\in\mathcal B$, Lemma~\ref{fmetric} bounds
$\|G-\widehat P(v)\|_2$ and the first three derivatives of
$\widehat P,\widehat\rho$ by $C\sqrt{d_j}$, since
$d_0(x_j,b)+h_j\le2d_j$. Since $A_{x_j,b}=I+o(1)$, the normalized derivatives of $\eta$
through order two are bounded. In particular,
\[
 \|q-1\|_2+\|\widehat K\|_\infty+\|\widehat\tau\|_\infty
 \le C\sqrt{d_j}.
\]
Thus each localized term on the right
of \eqref{fint} and the corresponding target curvature integral
cost at most $C\sqrt{d_j}$. Lemma~\ref{lem:four-band} gives
\[
 \mathcal D=2\int_D\eta K_\gamma\,dA_\gamma+o(S).
\]
\smallskip
\noindent\textit{The total curvature.}
Apply Gram--Schmidt with respect to $\gamma$ to the Cartesian frame on all of $D$ and put
$\theta(X)=\gamma(\nabla^\gamma_X E_1,E_2)$. Then $d\theta=-K_\gamma\,dA_\gamma$.
On each collar patch $\gamma$ is uniformly equivalent to the Euclidean
metric, so differentiating the frame gives $|\theta|\le C\sqrt{d_j}/b$
in the original coordinates. These patches cover $\operatorname{supp}d\eta$
and have area $O(b^2)$ each. By Stokes,
\[
 \left|\int_D\eta K_\gamma\,dA_\gamma\right|
 =\left|\int_Dd\eta\wedge\theta\right|
 \le C\sum_{j\in\mathcal B}\sqrt{d_j}=o(S).
\]
Finally ${\rm Ric}\ge0$ gives $\mathcal D\ge0$.
\end{proof}

\begin{proof}[\bf Completion of the proof of Proposition~\ref{prop:four-splitting}]
If $t-|F(x)|>Ab$ for fixed sufficiently large $A$, then
$F(B_b(x))$ lies in a fixed normalized disk where $\eta=1$.
Writing $h=h(x,b)$, Lemma~\ref{fmetric} gives
\[
 |\partial\widehat\Gamma|\le
 C(|\partial^2\widehat P|+|\partial\widehat P|^2)=o(\sqrt h),
 \qquad |\widehat\Gamma(0)|^4=o(h).
\]
Test \eqref{fexcess} with $C_*=-\widehat\Gamma(0)$. Then
\[
 \nabla^2v-C_*(dv,dv)=\widehat T+
 (\widehat\Gamma(0)-\widehat\Gamma(v))(dv,dv)
 =\widehat T+o(\sqrt h).
\]
Since $\mathcal{R}_v\le C\widehat U$, $\widehat\rho\le C$ and
$|\widehat T|^2+\widehat U=b^2(|T|^2+U)$, we obtain
\[
 e(x,b)\le C\int_{B_b(x)}\frac{\eta}{\rho}(|T|^2+U)\,d\mu+o(h).
\]
Indeed $\widehat\rho^{-1}d\mu/V=b^{-2}\rho^{-1}d\mu$.
Integrate against $d\mu(x)/V_b(x)$. For
$f=\eta(|T|^2+U)/\rho$ extended by zero off $\Omega$, we have
\[
 \int_{\Omega}\int_{B_b(x)}f(w)\,d\mu(w)\frac{d\mu(x)}{V_b(x)}
 \le\int_\Omega f(w)\left(\int_{B_b(w)}\frac{d\mu(x)}{V_b(x)}\right)
 d\mu(w)\le C\mathcal D
\]
by Fubini and doubling. Lemma~\ref{lem:total-error} bounds the
omitted collar and the integrated remainder by $o(S)$. Hence
Lemma~\ref{lem:four-covariant} gives
\[
 0<c\delta_i^2\le S=E_b\le C\mathcal D+o(S)=o(S),
\]
a contradiction. Thus $M$ splits off $\mathbb R^2$. Its complete
surface factor has $K_N={\rm Scal}_M/2\ge1$ and is compact by Bonnet--Myers.
\end{proof}

\section{Non-rigidity for $n\geq 5$}\label{section5}
In this section, we show that the rigidity phenomenon fails
in every dimension $n\geq5$. More precisely, we construct
complete metrics with strictly positive Ricci curvature
whose asymptotic volume growth agrees with that of the
round product $S^2(1)\times\mathbb R^{n-2}$.

\begin{theorem}\label{thm:nonrigidity}
For every $n\geq5$ and $\sigma>0$, there exists a complete
smooth Riemannian metric $g$ on
$\mathbb R^{n-2}\times S^2$ satisfying
\[
 \operatorname{Ric}_g>0,\qquad
 \operatorname{Scal}_g>\sigma,\qquad
 \inf_M\operatorname{Scal}_g=\sigma,
\]
such that, for every $p\in M$,
\begin{equation}\label{eq:nonrigid-volume}
 \lim_{R\to\infty}
 \frac{\operatorname{Vol}_g(B_R(p))}
 {|B_{n-2}|R^{n-2}}
 =\frac{8\pi}{\sigma}.
\end{equation}
Moreover, the convergence is uniform in $p$.

In particular, equality in the sharp asymptotic volume
growth estimate does not imply an isometric splitting,
even after passing to a Riemannian covering.
\end{theorem}

\begin{proof}
It suffices to consider the normalization $\sigma=2$.
Set $m=n-2\geq3$ and let $g_{\mathbb{S}^{k}}$ denote the standard
round metric of sectional curvature one on $S^k$.

Consider a doubly warped product metric on
$\mathbb R^m\times S^2$ of the form
\begin{equation}\label{eq:nonrigid-metric}
 g=dr^2+h(r)^2g_{\mathbb{S}^{m-1}}+f(r)^2g_{\mathbb{S}^{2}},
\end{equation}
where $r$ is the Euclidean radial coordinate on $\mathbb R^m$.

Set
\[
 \delta=\frac1{10},\qquad
 L=\sqrt m,\qquad
 a=\frac2{m-1},\qquad
 t=\frac rL,\qquad D=1+t^2.
\]
Define
\begin{equation}\label{eq:nonrigid-functions}
 \begin{aligned}
 f(r)&=1-\delta D^{-1/4},\\
 h'(r)&=1-\delta a t^2D^{-5/4},
 \qquad h(0)=0.
 \end{aligned}
\end{equation}
In particular, the warping functions satisfy
\[
 1-h'(r)=\frac{4r}{m-1}f'(r).
\]

Since $f$ is a smooth even function and $h$ extends to a
smooth odd function with $h'(0)=1$, the metric extends
smoothly across $r=0$.

Put
\[
 H(r)=\frac{h(r)}r,\qquad H(0)=1.
\]
Since $m\geq3$, we have $0<a\leq1$. It follows that
\begin{equation}\label{eq:nonrigid-range}
 \frac9{10}\leq f\leq h'\leq1,
 \qquad \frac9{10}\leq H\leq1.
\end{equation}
Consequently, $g$ is uniformly equivalent to the complete
product metric $g_{\mathbb R^m}+g_{\mathbb{S}^{2}}$, and hence is
complete. Moreover,
\begin{equation}\label{eq:nonrigid-infinity}
 \lim_{r\to\infty}f(r)
 =\lim_{r\to\infty}h'(r)
 =\lim_{r\to\infty}H(r)=1.
\end{equation}

Let $\lambda_r$, $\lambda_\theta$ and $\lambda_z$ denote
the Ricci eigenvalues in the radial, $S^{m-1}$ and $S^2$
directions, respectively.
The sectional curvatures of radial planes are
$-h''/h$ and $-f''/f$. The sectional curvatures of planes
tangent to the two spherical factors are
$(1-h'^2)/h^2$ and $(1-f'^2)/f^2$, respectively.
The mixed sectional curvature is $-h'f'/(hf)$.
Taking the corresponding traces gives
\begin{align}
 \lambda_r
 &=-(m-1)\frac{h''}{h}-2\frac{f''}{f},
 \label{eq:nonrigid-ric-r}\\
 \lambda_\theta
 &=(m-2)\frac{1-h'^2}{h^2}
   -\frac{h''}{h}-2\frac{h'f'}{hf},
 \label{eq:nonrigid-ric-theta}\\
 \lambda_z
 &=\frac{1-f'^2}{f^2}
   -\frac{f''}{f}-(m-1)\frac{h'f'}{hf}.
 \label{eq:nonrigid-ric-z}
\end{align}

Differentiating \eqref{eq:nonrigid-functions}, we obtain
\begin{align*}
 h''&=-\frac{\delta a}{L}
 t\left(2-\frac{t^2}{2}\right)D^{-9/4},\\
 f'&=\frac{\delta}{2L}tD^{-5/4},\\
 f''&=\frac{\delta}{2L^2}
 \left(1-\frac{3t^2}{2}\right)D^{-9/4}.
\end{align*}
For convenience, set
\[
 Q=\frac{\delta}{L^2}D^{-9/4}>0.
\]

We first estimate the radial Ricci curvature.
Since $(m-1)a=2$, using \eqref{eq:nonrigid-range} gives
\begin{align*}
 \frac{\lambda_r}{Q}
 =\frac{4-t^2}{H}
   -\frac{1-3t^2/2}{f}\geq4-\frac{10}{9}
   +\left(\frac32-\frac{10}{9}\right)t^2=\frac{26}{9}+\frac7{18}t^2>0.
\end{align*}
Thus $\lambda_r>0$.

For the angular directions, observe that
\[
 (m-2)a=\frac{2(m-2)}{m-1}\geq1.
\]
Substituting the derivatives into
\eqref{eq:nonrigid-ric-theta}, we obtain
\begin{align*}
 \frac{\lambda_\theta}{Q}
 &=(m-2)a\frac{(1+h')D}{H^2}
   +\frac{a(2-t^2/2)}{H}
   -\frac{h'D}{Hf}\\
 &\geq\frac{19}{10}D-\frac59t^2
       -\frac{100}{81}D\\
 &\geq\left(\frac{19}{10}-\frac59
       -\frac{100}{81}\right)D\\
 &=\frac{89}{810}D>0.
\end{align*}
Hence $\lambda_\theta>0$.

Finally, we prove the stronger estimate $\lambda_z>1$.
By \eqref{eq:nonrigid-ric-z},
\begin{equation}\label{eq:nonrigid-sphere}
 f^2(\lambda_z-1)
 =1-f^2-f'^2-ff''-(m-1)\frac{fh'f'}h.
\end{equation}
Since $L^2=m$ and $t^2\leq D$, we have
\begin{align*}
 1-f^2&=\delta D^{-1/4}(1+f),\\
 f'^2&\leq\frac{\delta^2}{4m}D^{-1/4},\\
 ff''&\leq\frac{\delta}{2m}D^{-1/4},\\
 (m-1)\frac{fh'f'}h
 &\leq\frac{5(m-1)\delta}{9m}D^{-1/4}.
\end{align*}
It follows that
\begin{align*}
 f^2(\lambda_z-1)
 &\geq\delta D^{-1/4}
 \left[
 1+f-\frac1m
 \left(\frac{\delta}{4}+\frac12+\frac{5(m-1)}9\right)
 \right]\\
 &\geq\delta D^{-1/4}
 \left(\frac{19}{10}-\frac59\right)>0.
\end{align*}
Therefore $\lambda_z>1$.

All these estimates extend to $r=0$ by continuity.
In particular,
\[
 \operatorname{Ric}_g>0.
\]
Moreover, taking the trace of the Ricci tensor gives
\begin{equation}\label{eq:nonrigid-scalar}
 \operatorname{Scal}_g
 =\lambda_r+(m-1)\lambda_\theta+2\lambda_z>2.
\end{equation}
By the explicit formulas,
\[
 \lambda_r\longrightarrow0,\qquad
 \lambda_\theta\longrightarrow0,\qquad
 \lambda_z\longrightarrow1
\]
as $r\to\infty$. Consequently,
\[
 \inf_M\operatorname{Scal}_g=2.
\]

We next show that the metric satisfies
\begin{equation}\label{eq:nonrigid-volume-normalized}
 \lim_{R\to\infty}
 \frac{\operatorname{Vol}_g(B_R(p))}{|B_{m}|R^m}
 =4\pi
\end{equation}
uniformly in $p$.
First, introduce the global Euclidean coordinate
$y=h(r)\theta$ on the first factor, where
$\theta\in S^{m-1}$. This is well defined since $h(0)=0$
and $h'\geq9/10$. Writing $s=|y|=h(r)$, we have
\[
 g=\frac{ds^2}{h'(r)^2}
   +s^2g_{\mathbb{S}^{m-1}}+f(r)^2g_{\mathbb{S}^{2}}.
\]
Since $h'\leq1$, the projection
\[
 \pi:(M,g)\longrightarrow\mathbb R^m,
 \qquad \pi(r,\theta,z)=h(r)\theta
\]
is $1$-Lipschitz. The volume element becomes
\[
 d\mu_g=\frac{f^2}{h'}\,dy\,dA_{g_{\mathbb{S}^{2}}}.
\]
By \eqref{eq:nonrigid-range},
\[
 \frac{f^2}{h'}\leq f<1.
\]
Since $\pi(B_R(p))\subset B_R^{\mathbb R^m}(\pi(p))$,
we conclude that
\begin{equation}\label{eq:nonrigid-upper}
 \operatorname{Vol}_g(B_R(p))
 <4\pi|B_{m}|R^m
 \qquad(p\in M,\ R>0).
\end{equation}

To obtain the reverse asymptotic inequality, return to the
original Euclidean coordinate $x=r\theta$. Since $H,f\leq1$,
\[
 g\leq g_{\mathbb R^m}+g_{\mathbb{S^{2}}},\qquad
 d\mu_g=H^{m-1}f^2\,dx\,dA_{g_{\mathbb{S}^{2}}}.
\]
By \eqref{eq:nonrigid-infinity}, for every $\varepsilon>0$
there exists $A>0$ such that
\[
 H^{m-1}f^2\geq1-\varepsilon
 \qquad\text{whenever }|x|\geq A.
\]

Fix $p=(x_0,z_0)\in M$. Since the diameter of the unit
round sphere is $\pi$, for every $R>\pi$,
\[
 B_{R-\pi}^{\mathbb R^m}(x_0)\times S^2
 \subset B_R^g(p).
\]
Removing the region $|x|<A$, we obtain
\[
 \operatorname{Vol}_g(B_R(p))
 \geq4\pi(1-\varepsilon)|B_{m}|
 \bigl((R-\pi)^m-A^m\bigr).
\]
Dividing by $|B_{m}|R^m$ and letting $R\to\infty$ gives
\[
 \liminf_{R\to\infty}
 \frac{\operatorname{Vol}_g(B_R(p))}{|B_{m}|R^m}
 \geq4\pi(1-\varepsilon).
\]
Letting $\varepsilon\downarrow0$ and using
\eqref{eq:nonrigid-upper}, we conclude that
\[
 \displaystyle
 \lim_{R\to\infty}
 \frac{\operatorname{Vol}_g(B_R(p))}{|B_{m}|R^m}
 =4\pi.
\]
Both estimates are independent of $p$, so the convergence
is uniform in the center.

For arbitrary $\sigma>0$, define
\[
 \widehat g=\frac2{\sigma}g.
\]
Then
\[
 \operatorname{Ric}_{\widehat g}>0,\qquad
 \operatorname{Scal}_{\widehat g}>\sigma,\qquad
 \inf_M\operatorname{Scal}_{\widehat g}=\sigma.
\]
Since $n-m=2$, the scaling behavior of volume gives
\begin{align}
 \lim_{R\to\infty}
 \frac{\operatorname{Vol}_{\widehat g}
       (B_R^{\widehat g}(p))}{|B_{m}|R^m}
 =\left(\frac2{\sigma}\right)^{(n-m)/2}
 \lim_{R\to\infty}
 \frac{\operatorname{Vol}_g(B_R^g(p))}{|B_{m}|R^m}=\frac{8\pi}{\sigma}.\notag
\end{align}

On the other hand, every Riemannian product with a
nontrivial Euclidean factor admits a nonzero parallel
vector field $V$, which necessarily satisfies
\[
 \operatorname{Ric}(V,V)=0.
\]
This contradicts the strict positivity of the Ricci
curvature. Since positive Ricci curvature is preserved
under Riemannian coverings, the same conclusion holds
on every covering space.
\end{proof}

\begin{remark}
The preceding examples satisfy the stronger property
\[
 \operatorname{Vol}_g(B_R(p))
 <\frac{8\pi}{\sigma}|B_{n-2}|R^{n-2}
\]
for every finite radius $R>0$ and every $p\in M$, while
\[
 \sup_{\substack{p\in M\\R>0}}
 \frac{\operatorname{Vol}_g(B_R(p))}
      {|B_{n-2}|R^{n-2}}
 =\frac{8\pi}{\sigma}.
\]
Thus the optimal coefficient can be approached uniformly
at infinity by metrics with strictly positive Ricci
curvature.
\end{remark}

${}$




 


\begin{thebibliography}{99}

\bibitem{AB16}
Luigi Ambrosio, J\'er\^ome Bertrand. 
\textit{On the Regularity of Alexandrov Surfaces with Curvature
Bounded Below.}
Anal. Geom. Metr. Spaces {\bf 4} (2016), no. 1, 282–287.

\bibitem{AH18}
Luigi Ambrosio, Shouhei Honda.
\textit{Local spectral convergence in RCD$^{\ast}$(K,N) spaces.}
Nonlinear Analysis, Volume 177, Part A, 2018, Pages 1-23,



\bibitem{AHT18}
Luigi Ambrosio, Shouhei Honda, David Tewodrose. 
\textit{Short-time behavior of the heat kernel and Weyl’s law on RCD$^{\ast}$ (K, N)-spaces.}
Ann Glob Anal Geom {\bf 53}, 97–119 (2018).

\bibitem{APS15}
Luigi Ambrosio, Andrea Pinamonti, Gareth Speight.
\textit{Tensorization of Cheeger energies, the space $H^{1,1}$ and the area formula for graphs.}
Adv. Math. {\bf 281}, 1145-1177 (2015).



\bibitem{Ant26}
Gioacchino Antonelli. 
\textit{Universal volume growth bounds from positive intermediate curvature.}
arXiv:2608.14507 [math.DG].

\bibitem{CT22}
Gilles Carron, David Tewodrose
\textit{A rigidity result for metric measure spaces with Euclidean heat kernel}, 
J.~\'Ec.~polytech.~Math. \textbf{9} (2022), 101--154.

\bibitem{CC97}
Jeff Cheeger, Tobias H. Colding. 
\textit{On the structure of spaces with Ricci curvature bounded
below. I.}
Journal of Differential Geometry, {\bf 46}(3):406–480, 1997.

\bibitem{CLS23}
Otis Chodosh, Chao Li, Douglas Stryker. 
\textit{Volume growth of 3-manifolds with scalar curvature lower bounds.}
Proceedings of the American Mathematical Society, {\bf 151}(10):4501–4511, 2023

\bibitem{DPG18}
Guido De Philippis, Nicola Gigli. 
\textit{Non-collapsed spaces with Ricci curvature bounded from
below.}
J. Éc. Polytech., Math. 5, 613-650 (2018).


\bibitem{Ge26}
Jian Ge.
\textit{Heat kernel geometry and Gromov's volume growth conjecture.} 
arXiv:2608.13553, 2026.

\bibitem{Gig26}
Nicola Gigli. 
\textit{The splitting theorem in non-smooth context.}
Memoirs of the American Mathematical Society 1609

\bibitem{Gro86}
Mikhail Gromov. 
\textit{Large Riemannian manifolds.}
In Curvature and Topology of Riemannian Manifolds (Katata, 1985), volume 1201 of Lecture Notes in Mathematics, pages 108–121.
Springer, Berlin, 1986

\bibitem{JLZ16}
Renjin Jiang, Huaiqian Li, Huichun Zhang.
\textit{Heat kernel bounds on metric measure spaces and some applications.} 
Potential Anal {\bf 44}, 601–627 (2016). 

\bibitem{KW11}
Vitali Kapovitch and Burkhard Wilking. 
\textit{Structure of fundamental groups of manifolds with Ricci curvature bounded below.}
arXiv:1105.5955 [math.DG] 


\bibitem{KZ26}
Bochao Kong, Xingyu Zhu. 
\textit{Positive scalar curvature and volume growth.} 
arXiv:2608.14438 [math.DG]



\bibitem{Kot07}
Brett Kotschwar.
\textit{Hamilton's gradient estimate for the heat kernel on complete manifolds.}
Proc. Am. Math. Soc. {\bf 135}, No. 9, 3013-3019 (2007).

\bibitem{LS23}
Alexander Lytchak, Stephan Stadler. 
\textit{Ricci curvature in dimension 2.}
Journal of the European Mathematical Society, 25(3):845–867, 2023


\bibitem{MN19}
Andrea Mondino, Aaron Naber. 
\textit{Structure theory of metric-measure spaces with lower Ricci
curvature bounds.}
J. Eur. Math. Soc. {\bf 21} (2019), no. 6, pp. 1809–1854


\bibitem{MW26}
Ovidiu Munteanu and Jiaping Wang. 
\textit{Geometry of three-dimensional manifolds with positive
scalar curvature.}
American Journal of Mathematics, 148(1):131–160, 2026

\bibitem{Tro23}
Marc Troyanov.
\textit{On Alexandrov's Surfaces with Bounded Integral Curvature.}
Fillastre, François (ed.) et al., Reshetnyak’s theory of subharmonic metrics. Cham: Springer. 9-34 (2023).




\bibitem{WXZZ24}
Jinmin Wang, Zhizhang Xie, Bo Zhu, Xingyu Zhu. 
\textit{Positive scalar curvature meets Ricci limit spaces. }Manuscripta Mathematica, 175(3-4):943–969, 2024

\bibitem{WXZ25}
Guodong Wei, Guoyi Xu, and Shuai Zhang. 
\textit{Volume growth and positive scalar curvature.}
Transactions of the American Mathematical Society, 378(9):6109–6136, 2025


\end{thebibliography}
\end{document}